\documentclass[11pt]{amsart}
\usepackage[T1]{fontenc}
\usepackage{lmodern}
\usepackage[utf8]{inputenc}
\usepackage{amsmath,amssymb,amsthm}
\usepackage[a4paper,hmargin=2.8cm,vmargin=2.9cm]{geometry}
\usepackage{microtype}
\usepackage{tikz}
\usepackage{booktabs}
\usepackage{enumitem}
\usepackage[hidelinks]{hyperref}
\hypersetup{pdftitle={The k-cut complexes of circular and M\"obius ladders}}

\setlist{itemsep=1pt,topsep=3pt}
\setlist[enumerate,1]{label=\textup{(\alph*)}}
\numberwithin{equation}{section}

\theoremstyle{plain}
\newtheorem{theorem}{Theorem}[section]
\newtheorem{lemma}[theorem]{Lemma}
\newtheorem{proposition}[theorem]{Proposition}
\newtheorem{corollary}[theorem]{Corollary}
\newtheorem{question}[theorem]{Question}
\theoremstyle{definition}
\newtheorem{definition}[theorem]{Definition}
\newtheorem{example}[theorem]{Example}

\newcommand{\Zn}{\mathbb{Z}_n}
\newcommand{\Hr}{\widetilde{H}}
\newcommand{\chir}{\widetilde{\chi}}
\newcommand{\sm}{\setminus}
\newcommand{\cov}{\lessdot}
\newcommand{\w}[1]{\texttt{#1}}
\newcommand{\G}[2]{G^{#1}_{#2}}
\newcommand{\cC}{\mathcal{C}}
\newcommand{\cU}{\mathcal{U}}
\newcommand{\cG}{\mathcal{G}}
\newcommand{\cR}{\mathcal{R}}
\newcommand{\cS}{\mathcal{S}}
\newcommand{\cT}{\mathcal{T}}
\newcommand{\cI}{\mathcal{I}}
\newcommand{\cZ}{\mathcal{Z}}
\newcommand{\Ttop}{\mathcal{T}^{\mathrm{top}}}
\newcommand{\Tlow}{\mathcal{T}^{\mathrm{low}}}

\tikzset{lad/.style={black!30,line width=0.5pt}, ind/.style={black,line width=1.1pt},
  hn/.style={inner sep=2.5pt,align=center}, hp/.style={line width=1.7pt}, ho/.style={black!45,line width=0.5pt}}
\newcommand{\Vb}[2]{\fill (#1,#2) circle (2.1pt);}
\newcommand{\Vw}[2]{\filldraw[fill=white,draw=black!55] (#1,#2) circle (2.1pt);}
\newcommand{\Vg}[2]{\fill[black!40] (#1,#2) circle (2.1pt);}
\newcommand{\Vgw}[2]{\filldraw[fill=white,draw=black!30] (#1,#2) circle (2.1pt);}
\newcommand{\Vc}[2]{\draw[thick] (#1,#2) circle (4.4pt);}
\newcommand{\Cl}[2]{\node[below,font=\scriptsize] at (#1,-0.2) {$#2$};}
\newcommand{\Clg}[2]{\node[below,font=\scriptsize,black!50] at (#1,-0.2) {$#2$};}
\newcommand{\figCL}{%
\begin{tikzpicture}[x=0.62cm,y=0.62cm,baseline=(current bounding box.center)]
\draw[lad] (0,0)--(5,0) (0,1)--(5,1) (0,0)--(0,1) (1,0)--(1,1) (2,0)--(2,1) (3,0)--(3,1) (4,0)--(4,1) (5,0)--(5,1) (5,0)--(6,0) (5,1)--(6,1);
\draw[lad,densely dotted] (6,0)--(6,1);
\draw[ind] (0,0)--(0,1) (0,0)--(1,0) (0,1)--(1,1) (1,0)--(1,1) (1,0)--(2,0) (1,1)--(2,1) (2,0)--(2,1) (2,0)--(3,0) (2,1)--(3,1) (3,0)--(3,1) (3,0)--(4,0) (3,1)--(4,1) (4,0)--(4,1) (4,0)--(5,0) (4,1)--(5,1) (5,0)--(5,1) (5,0)--(6,0) (5,1)--(6,1);
\Vb{0}{0}\Vb{0}{1}\Vb{1}{0}\Vb{1}{1}\Vb{2}{0}\Vb{2}{1}\Vb{3}{0}\Vb{3}{1}\Vb{4}{0}\Vb{4}{1}\Vb{5}{0}\Vb{5}{1}\Vg{6}{0}\Vg{6}{1}
\Cl{0}{0}\Cl{1}{1}\Cl{2}{2}\Cl{3}{3}\Cl{4}{4}\Cl{5}{5}\Clg{6}{0}
\end{tikzpicture}}
\newcommand{\figM}{%
\begin{tikzpicture}[x=0.62cm,y=0.62cm,baseline=(current bounding box.center)]
\draw[lad] (0,0)--(5,0) (0,1)--(5,1) (0,0)--(0,1) (1,0)--(1,1) (2,0)--(2,1) (3,0)--(3,1) (4,0)--(4,1) (5,0)--(5,1) (5,0)--(6,1) (5,1)--(6,0);
\draw[lad,densely dotted] (6,0)--(6,1);
\draw[ind] (0,0)--(0,1) (0,0)--(1,0) (0,1)--(1,1) (1,0)--(1,1) (1,0)--(2,0) (1,1)--(2,1) (2,0)--(2,1) (2,0)--(3,0) (2,1)--(3,1) (3,0)--(3,1) (3,0)--(4,0) (3,1)--(4,1) (4,0)--(4,1) (4,0)--(5,0) (4,1)--(5,1) (5,0)--(5,1) (5,0)--(6,1) (5,1)--(6,0);
\Vb{0}{0}\Vb{0}{1}\Vb{1}{0}\Vb{1}{1}\Vb{2}{0}\Vb{2}{1}\Vb{3}{0}\Vb{3}{1}\Vb{4}{0}\Vb{4}{1}\Vb{5}{0}\Vb{5}{1}\Vg{6}{0}\Vg{6}{1}
\Cl{0}{0}\Cl{1}{1}\Cl{2}{2}\Cl{3}{3}\Cl{4}{4}\Cl{5}{5}\Clg{6}{0}
\end{tikzpicture}}
\newcommand{\figGrid}{%
\begin{tikzpicture}[x=0.62cm,y=0.62cm,baseline=(current bounding box.center)]
\draw[lad] (0,0)--(3,0) (0,1)--(3,1) (0,0)--(0,1) (1,0)--(1,1) (2,0)--(2,1) (3,0)--(3,1);
\draw[ind] (0,0)--(0,1) (0,0)--(1,0) (0,1)--(1,1) (1,0)--(1,1) (1,0)--(2,0) (1,1)--(2,1) (2,0)--(2,1) (2,0)--(3,0) (2,1)--(3,1) (3,0)--(3,1);
\Vb{0}{0}\Vb{0}{1}\Vb{1}{0}\Vb{1}{1}\Vb{2}{0}\Vb{2}{1}\Vb{3}{0}\Vb{3}{1}
\Cl{0}{1}\Cl{1}{2}\Cl{2}{3}\Cl{3}{4}
\end{tikzpicture}}
\newcommand{\figWord}{%
\begin{tikzpicture}[x=0.62cm,y=0.62cm,baseline=(current bounding box.center)]
\draw[lad] (0,0)--(5,0) (0,1)--(5,1) (0,0)--(0,1) (1,0)--(1,1) (2,0)--(2,1) (3,0)--(3,1) (4,0)--(4,1) (5,0)--(5,1);
\draw[ind] (0,0)--(0,1) (0,0)--(1,0) (1,0)--(2,0) (4,1)--(5,1) (5,0)--(5,1);
\Vb{0}{0}\Vb{0}{1}\Vb{1}{0}\Vw{1}{1}\Vb{2}{0}\Vw{2}{1}\Vw{3}{0}\Vw{3}{1}\Vw{4}{0}\Vb{4}{1}\Vb{5}{0}\Vb{5}{1}
\Cl{0}{1}\Cl{1}{2}\Cl{2}{3}\Cl{3}{4}\Cl{4}{5}\Cl{5}{6}
\end{tikzpicture}}
\newcommand{\figJa}{%
\begin{tikzpicture}[x=0.62cm,y=0.62cm,baseline=(current bounding box.center)]
\draw[lad] (0,0)--(1,0) (0,1)--(1,1) (0,0)--(0,1) (1,0)--(1,1);
\Vb{0}{0}\Vw{0}{1}\Vw{1}{0}\Vb{1}{1}
\end{tikzpicture}}
\newcommand{\figJb}{%
\begin{tikzpicture}[x=0.62cm,y=0.62cm,baseline=(current bounding box.center)]
\draw[lad] (0,0)--(1,0) (0,1)--(1,1) (0,0)--(0,1) (1,0)--(1,1);
\draw[ind] (0,0)--(1,0);
\Vb{0}{0}\Vw{0}{1}\Vb{1}{0}\Vw{1}{1}
\end{tikzpicture}}
\newcommand{\figJc}{%
\begin{tikzpicture}[x=0.62cm,y=0.62cm,baseline=(current bounding box.center)]
\draw[lad] (0,0)--(2,0) (0,1)--(2,1) (0,0)--(0,1) (1,0)--(1,1) (2,0)--(2,1);
\draw[ind] (0,0)--(1,0) (1,0)--(1,1) (1,1)--(2,1);
\Vb{0}{0}\Vw{0}{1}\Vb{1}{0}\Vb{1}{1}\Vw{2}{0}\Vb{2}{1}
\end{tikzpicture}}
\newcommand{\figRuleX}{%
\begin{tikzpicture}[x=0.62cm,y=0.62cm,baseline=(current bounding box.center)]
\draw[lad] (0,0)--(6,0) (0,1)--(6,1) (0,0)--(0,1) (1,0)--(1,1) (2,0)--(2,1) (3,0)--(3,1) (4,0)--(4,1) (5,0)--(5,1) (6,0)--(6,1);
\draw[ind] (0,0)--(0,1) (0,0)--(1,0) (0,1)--(1,1) (1,0)--(1,1) (1,0)--(2,0) (2,0)--(3,0) (3,0)--(3,1) (3,1)--(4,1) (4,1)--(5,1) (5,1)--(6,1) (6,0)--(6,1);
\Vb{0}{0}\Vb{0}{1}\Vb{1}{0}\Vb{1}{1}\Vb{2}{0}\Vw{2}{1}\Vb{3}{0}\Vb{3}{1}\Vw{4}{0}\Vb{4}{1}\Vw{5}{0}\Vb{5}{1}\Vb{6}{0}\Vb{6}{1}
\Vc{3}{0}
\Cl{0}{1}\Cl{1}{2}\Cl{2}{3}\Cl{3}{4}\Cl{4}{5}\Cl{5}{6}\Cl{6}{7}
\end{tikzpicture}}
\newcommand{\figRuleY}{%
\begin{tikzpicture}[x=0.62cm,y=0.62cm,baseline=(current bounding box.center)]
\draw[lad] (0,0)--(6,0) (0,1)--(6,1) (0,0)--(0,1) (1,0)--(1,1) (2,0)--(2,1) (3,0)--(3,1) (4,0)--(4,1) (5,0)--(5,1) (6,0)--(6,1);
\draw[ind] (0,0)--(0,1) (0,0)--(1,0) (0,1)--(1,1) (1,0)--(1,1) (1,0)--(2,0) (3,1)--(4,1) (4,1)--(5,1) (5,1)--(6,1) (6,0)--(6,1);
\Vb{0}{0}\Vb{0}{1}\Vb{1}{0}\Vb{1}{1}\Vb{2}{0}\Vw{2}{1}\Vw{3}{0}\Vb{3}{1}\Vw{4}{0}\Vb{4}{1}\Vw{5}{0}\Vb{5}{1}\Vb{6}{0}\Vb{6}{1}
\Cl{0}{1}\Cl{1}{2}\Cl{2}{3}\Cl{3}{4}\Cl{4}{5}\Cl{5}{6}\Cl{6}{7}
\end{tikzpicture}}
\newcommand{\figRuleExX}{%
\begin{tikzpicture}[x=0.62cm,y=0.62cm,baseline=(current bounding box.center)]
\draw[lad] (0,0)--(3,0) (0,1)--(3,1) (0,0)--(0,1) (1,0)--(1,1) (2,0)--(2,1) (3,0)--(3,1);
\draw[ind] (0,0)--(0,1) (0,0)--(1,0) (0,1)--(1,1) (1,0)--(1,1) (1,0)--(2,0) (2,0)--(3,0);
\Vb{0}{0}\Vb{0}{1}\Vb{1}{0}\Vb{1}{1}\Vb{2}{0}\Vw{2}{1}\Vb{3}{0}\Vw{3}{1}
\Vc{2}{0}
\Cl{0}{1}\Cl{1}{2}\Cl{2}{3}\Cl{3}{4}
\end{tikzpicture}}
\newcommand{\figRuleExY}{%
\begin{tikzpicture}[x=0.62cm,y=0.62cm,baseline=(current bounding box.center)]
\draw[lad] (0,0)--(3,0) (0,1)--(3,1) (0,0)--(0,1) (1,0)--(1,1) (2,0)--(2,1) (3,0)--(3,1);
\draw[ind] (0,0)--(0,1) (0,0)--(1,0) (0,1)--(1,1) (1,0)--(1,1);
\Vb{0}{0}\Vb{0}{1}\Vb{1}{0}\Vb{1}{1}\Vw{2}{0}\Vw{2}{1}\Vb{3}{0}\Vw{3}{1}
\Cl{0}{1}\Cl{1}{2}\Cl{2}{3}\Cl{3}{4}
\end{tikzpicture}}
\newcommand{\figGamma}{%
\begin{tikzpicture}[x=0.9cm,y=0.9cm,baseline=(current bounding box.center)]
\draw[lad] (0,0)--(3,0) (0,1)--(3,1) (0,0)--(0,1) (1,0)--(1,1) (2,0)--(2,1) (3,0)--(3,1);
\draw[ind] (0,0)--(1,1) (0,1)--(1,0) (1,0)--(2,1) (1,1)--(2,0) (2,0)--(3,1) (2,1)--(3,0) (1,0)--(1,1) (2,0)--(2,1);
\Vb{0}{0}\Vb{0}{1}\Vb{1}{0}\Vb{1}{1}\Vb{2}{0}\Vb{2}{1}\Vb{3}{0}\Vb{3}{1}
\Cl{0}{1}\Cl{1}{2}\Cl{2}{3}\Cl{3}{4}
\end{tikzpicture}}
\newcommand{\figNeck}{%
\begin{tikzpicture}[x=0.62cm,y=0.62cm,baseline=(current bounding box.center)]
\draw[lad] (0,0)--(5,0) (0,1)--(5,1) (0,0)--(0,1) (1,0)--(1,1) (2,0)--(2,1) (3,0)--(3,1) (4,0)--(4,1) (5,0)--(5,1) (5,0)--(6,0) (5,1)--(6,1);
\draw[lad,densely dotted] (6,0)--(6,1);
\draw[ind] (0,0)--(1,0) (1,0)--(1,1) (1,1)--(2,1) (2,1)--(3,1) (3,1)--(4,1) (4,0)--(4,1) (4,0)--(5,0) (5,0)--(6,0);
\Vb{0}{0}\Vw{0}{1}\Vb{1}{0}\Vb{1}{1}\Vw{2}{0}\Vb{2}{1}\Vw{3}{0}\Vb{3}{1}\Vb{4}{0}\Vb{4}{1}\Vb{5}{0}\Vw{5}{1}\Vg{6}{0}\Vgw{6}{1}
\Cl{0}{0}\Cl{1}{1}\Cl{2}{2}\Cl{3}{3}\Cl{4}{4}\Cl{5}{5}\Clg{6}{0}
\end{tikzpicture}}
\newcommand{\figWind}{%
\begin{tikzpicture}[x=0.62cm,y=0.62cm,baseline=(current bounding box.center)]
\draw[lad] (0,0)--(5,0) (0,1)--(5,1) (0,0)--(0,1) (1,0)--(1,1) (2,0)--(2,1) (3,0)--(3,1) (4,0)--(4,1) (5,0)--(5,1) (5,0)--(6,0) (5,1)--(6,1);
\draw[lad,densely dotted] (6,0)--(6,1);
\draw[ind] (1,0)--(1,1) (1,1)--(2,1) (2,1)--(3,1) (3,1)--(4,1) (4,0)--(4,1) (4,0)--(5,0);
\Vw{0}{0}\Vw{0}{1}\Vb{1}{0}\Vb{1}{1}\Vw{2}{0}\Vb{2}{1}\Vw{3}{0}\Vb{3}{1}\Vb{4}{0}\Vb{4}{1}\Vb{5}{0}\Vw{5}{1}\Vgw{6}{0}\Vgw{6}{1}
\Cl{0}{0}\Cl{1}{1}\Cl{2}{2}\Cl{3}{3}\Cl{4}{4}\Cl{5}{5}\Clg{6}{0}
\end{tikzpicture}}
\newcommand{\figDouble}{%
\begin{tikzpicture}[x=0.62cm,y=0.62cm,baseline=(current bounding box.center)]
\draw[lad] (0,0)--(5,0) (0,1)--(5,1) (0,0)--(0,1) (1,0)--(1,1) (2,0)--(2,1) (3,0)--(3,1) (4,0)--(4,1) (5,0)--(5,1) (5,0)--(6,0) (5,1)--(6,1);
\draw[lad,densely dotted] (6,0)--(6,1);
\draw[ind] (1,0)--(1,1) (1,1)--(2,1) (4,0)--(4,1) (4,0)--(5,0);
\Vw{0}{0}\Vw{0}{1}\Vb{1}{0}\Vb{1}{1}\Vw{2}{0}\Vb{2}{1}\Vw{3}{0}\Vw{3}{1}\Vb{4}{0}\Vb{4}{1}\Vb{5}{0}\Vw{5}{1}\Vgw{6}{0}\Vgw{6}{1}
\Cl{0}{0}\Cl{1}{1}\Cl{2}{2}\Cl{3}{3}\Cl{4}{4}\Cl{5}{5}\Clg{6}{0}
\end{tikzpicture}}
\newcommand{\figGa}{%
\begin{tikzpicture}[x=0.62cm,y=0.62cm,baseline=(current bounding box.center)]
\draw[lad] (0,0)--(1,0) (0,1)--(1,1) (0,0)--(0,1) (1,0)--(1,1);
\draw[ind] (0,0)--(1,0);
\Vb{0}{0}\Vw{0}{1}\Vb{1}{0}\Vw{1}{1}
\end{tikzpicture}}
\newcommand{\figGb}{%
\begin{tikzpicture}[x=0.62cm,y=0.62cm,baseline=(current bounding box.center)]
\draw[lad] (0,0)--(1,0) (0,1)--(1,1) (0,0)--(0,1) (1,0)--(1,1);
\Vb{0}{0}\Vw{0}{1}\Vw{1}{0}\Vb{1}{1}
\end{tikzpicture}}
\newcommand{\figGc}{%
\begin{tikzpicture}[x=0.62cm,y=0.62cm,baseline=(current bounding box.center)]
\draw[lad] (0,0)--(2,0) (0,1)--(2,1) (0,0)--(0,1) (1,0)--(1,1) (2,0)--(2,1);
\draw[ind] (0,0)--(1,0) (1,0)--(1,1) (1,1)--(2,1);
\Vb{0}{0}\Vw{0}{1}\Vb{1}{0}\Vb{1}{1}\Vw{2}{0}\Vb{2}{1}
\end{tikzpicture}}
\newcommand{\figGd}{%
\begin{tikzpicture}[x=0.62cm,y=0.62cm,baseline=(current bounding box.center)]
\draw[lad] (0,0)--(2,0) (0,1)--(2,1) (0,0)--(0,1) (1,0)--(1,1) (2,0)--(2,1);
\draw[ind] (0,0)--(1,0) (1,0)--(1,1) (1,0)--(2,0);
\Vb{0}{0}\Vw{0}{1}\Vb{1}{0}\Vb{1}{1}\Vb{2}{0}\Vw{2}{1}
\Vc{1}{0}
\end{tikzpicture}}
\newcommand{\figGe}{%
\begin{tikzpicture}[x=0.62cm,y=0.62cm,baseline=(current bounding box.center)]
\draw[lad] (0,0)--(3,0) (0,1)--(3,1) (0,0)--(0,1) (1,0)--(1,1) (2,0)--(2,1) (3,0)--(3,1);
\draw[ind] (0,0)--(1,0) (1,0)--(1,1) (1,0)--(2,0) (1,1)--(2,1) (2,0)--(2,1) (2,0)--(3,0);
\Vb{0}{0}\Vw{0}{1}\Vb{1}{0}\Vb{1}{1}\Vb{2}{0}\Vb{2}{1}\Vb{3}{0}\Vw{3}{1}
\end{tikzpicture}}
\newcommand{\figGf}{%
\begin{tikzpicture}[x=0.62cm,y=0.62cm,baseline=(current bounding box.center)]
\draw[lad] (0,0)--(3,0) (0,1)--(3,1) (0,0)--(0,1) (1,0)--(1,1) (2,0)--(2,1) (3,0)--(3,1);
\draw[ind] (0,0)--(1,0) (1,0)--(1,1) (1,0)--(2,0) (1,1)--(2,1) (2,0)--(2,1) (2,1)--(3,1);
\Vb{0}{0}\Vw{0}{1}\Vb{1}{0}\Vb{1}{1}\Vb{2}{0}\Vb{2}{1}\Vw{3}{0}\Vb{3}{1}
\end{tikzpicture}}
\newcommand{\figHasseGrid}{%
\begin{tikzpicture}
\node[hn,font=\ttfamily\small] (ng00F) at (1.28,1.5) {00F};
\node[hn,font=\ttfamily\small] (ng0F1) at (2.739,1.5) {0F1};
\node[hn,font=\ttfamily\small] (ngF11) at (4.198,1.5) {F11};
\node[hn,font=\ttfamily\small] (ng0F0) at (5.657,1.5) {0F0};
\node[hn,font=\ttfamily\small] (ng1F1) at (7.116,1.5) {1F1};
\node[hn,font=\ttfamily\small] (ngF00) at (8.575,1.5) {F00};
\node[hn,font=\ttfamily\small] (ng1F0) at (10.034,1.5) {1F0};
\node[hn,font=\ttfamily\small] (ng11F) at (11.493,1.5) {11F};
\node[hn,font=\ttfamily\small] (ng0eF) at (0,0) {0.F};
\node[hn,draw,rounded corners=1.5pt,inner sep=2pt,font=\ttfamily\small] (ng001) at (1.28,0) {001};
\node[hn,font=\ttfamily\small] (ng011) at (2.56,0) {011};
\node[hn,font=\ttfamily\small] (ngFe1) at (3.84,0) {F.1};
\node[hn,font=\ttfamily\small] (ng010) at (5.12,0) {010};
\node[hn,font=\ttfamily\small] (ng101) at (6.4,0) {101};
\node[hn,font=\ttfamily\small] (ngFe0) at (7.68,0) {F.0};
\node[hn,font=\ttfamily\small] (ng100) at (8.96,0) {100};
\node[hn,draw,rounded corners=1.5pt,inner sep=2pt,font=\ttfamily\small] (ng110) at (10.24,0) {110};
\node[hn,font=\ttfamily\small] (ng1eF) at (11.52,0) {1.F};
\draw[hp] (ng00F)--(ng0eF);
\draw[ho] (ng00F)--(ng001);
\draw[ho] (ng0F1)--(ng001);
\draw[hp] (ng0F1)--(ng011);
\draw[ho] (ngF11)--(ng011);
\draw[hp] (ngF11)--(ngFe1);
\draw[hp] (ng0F0)--(ng010);
\draw[hp] (ng1F1)--(ng101);
\draw[hp] (ngF00)--(ngFe0);
\draw[ho] (ngF00)--(ng100);
\draw[hp] (ng1F0)--(ng100);
\draw[ho] (ng1F0)--(ng110);
\draw[ho] (ng11F)--(ng110);
\draw[hp] (ng11F)--(ng1eF);
\end{tikzpicture}}
\newcommand{\figHasseFrame}{%
\begin{tikzpicture}
\node[hn,font=\ttfamily\footnotesize] (ncFF0000FF) at (5.625,3.5) {FF0000FF\\[-2pt]{\rmfamily\scriptsize $T=\varnothing$}};
\node[hn,font=\ttfamily\footnotesize] (ncFF00001F) at (4.5,1.75) {FF00001F\\[-2pt]{\rmfamily\scriptsize $T=\{1\}$}};
\node[hn,font=\ttfamily\footnotesize] (ncFF0000F0) at (2.25,1.75) {FF0000F0\\[-2pt]{\rmfamily\scriptsize $T=\{2\}$}};
\node[hn,font=\ttfamily\footnotesize] (nc0F0000FF) at (9,1.75) {0F0000FF\\[-2pt]{\rmfamily\scriptsize $T=\{3\}$}};
\node[hn,font=\ttfamily\footnotesize] (ncF10000FF) at (6.75,1.75) {F10000FF\\[-2pt]{\rmfamily\scriptsize $T=\{4\}$}};
\node[hn,font=\ttfamily\footnotesize] (ncFF000010) at (3.375,0) {FF000010\\[-2pt]{\rmfamily\scriptsize $T=\{1,2\}$}};
\node[hn,font=\ttfamily\footnotesize] (ncF100001F) at (5.625,0) {F100001F\\[-2pt]{\rmfamily\scriptsize $T=\{1,4\}$}};
\node[hn,font=\ttfamily\footnotesize] (nc010000FF) at (7.875,0) {010000FF\\[-2pt]{\rmfamily\scriptsize $T=\{3,4\}$}};
\draw[hp] (ncFF0000FF)--(ncFF00001F);
\draw[ho] (ncFF0000FF)--(ncFF0000F0);
\draw[ho] (ncFF0000FF)--(nc0F0000FF);
\draw[ho] (ncFF0000FF)--(ncF10000FF);
\draw[ho] (ncFF00001F)--(ncFF000010);
\draw[hp] (ncFF0000F0)--(ncFF000010);
\draw[ho] (ncFF00001F)--(ncF100001F);
\draw[hp] (ncF10000FF)--(ncF100001F);
\draw[hp] (nc0F0000FF)--(nc010000FF);
\draw[ho] (ncF10000FF)--(nc010000FF);
\end{tikzpicture}}
\newcommand{\figHasseCone}{%
\begin{tikzpicture}
\node[hn,font=\ttfamily\footnotesize] (nc0F11F0) at (3.875,3.2) {0F11F0};
\node[hn,font=\ttfamily\footnotesize] (nc0Fe1F0) at (1.55,1.6) {0F.1F0};
\node[hn,font=\ttfamily\footnotesize] (nceF11F0) at (3.1,1.6) {.F11F0};
\node[hn,font=\ttfamily\footnotesize] (nc0F1eF0) at (4.65,1.6) {0F1.F0};
\node[hn,font=\ttfamily\footnotesize] (nc0F11Fe) at (6.2,1.6) {0F11F.};
\node[hn,font=\ttfamily\footnotesize] (nceFe1F0) at (1.938,0) {.F.1F0};
\node[hn,font=\ttfamily\footnotesize] (nceF1eF0) at (3.488,0) {.F1.F0};
\node[hn,draw,rounded corners=1.5pt,inner sep=2pt,font=\ttfamily\footnotesize] (nc0F1eFe) at (5.038,0) {0F1.F.};
\node[hn,font=\ttfamily\footnotesize] (nc0Fe1Fe) at (6.588,0) {0F.1F.};
\draw[ho] (nc0F11F0)--(nc0Fe1F0);
\draw[hp] (nc0F11F0)--(nceF11F0);
\draw[ho] (nc0F11F0)--(nc0F1eF0);
\draw[ho] (nc0F11F0)--(nc0F11Fe);
\draw[hp] (nc0Fe1F0)--(nceFe1F0);
\draw[ho] (nceF11F0)--(nceFe1F0);
\draw[ho] (nceF11F0)--(nceF1eF0);
\draw[hp] (nc0F1eF0)--(nceF1eF0);
\draw[ho] (nc0F1eF0)--(nc0F1eFe);
\draw[ho] (nc0F11Fe)--(nc0F1eFe);
\draw[ho] (nc0Fe1F0)--(nc0Fe1Fe);
\draw[hp] (nc0F11Fe)--(nc0Fe1Fe);
\end{tikzpicture}}
\newcommand{\figHassePrivate}{%
\begin{tikzpicture}
\node[hn,font=\ttfamily\footnotesize] (nceF00F1) at (0.75,1.05) {.F00F1};
\node[hn,font=\ttfamily\footnotesize] (nc0Fe0F1) at (2.25,1.05) {0F.0F1};
\node[hn,font=\ttfamily\footnotesize] (nceF0eF1) at (0,0) {.F0.F1};
\node[hn,font=\ttfamily\footnotesize] (nceFe0F1) at (1.5,0) {.F.0F1};
\node[hn,font=\ttfamily\footnotesize] (nc0Fe0Fe) at (3,0) {0F.0F.};
\node[hn,font=\ttfamily\footnotesize] (nceF11F0) at (5.7,1.05) {.F11F0};
\node[hn,font=\ttfamily\footnotesize] (nc1Fe1F0) at (7.2,1.05) {1F.1F0};
\node[hn,font=\ttfamily\footnotesize] (nceF1eF0) at (4.95,0) {.F1.F0};
\node[hn,font=\ttfamily\footnotesize] (nceFe1F0) at (6.45,0) {.F.1F0};
\node[hn,font=\ttfamily\footnotesize] (nc1Fe1Fe) at (7.95,0) {1F.1F.};
\node[hn,font=\ttfamily\footnotesize] (nc0F1eF1) at (0.75,-1.05) {0F1.F1};
\node[hn,font=\ttfamily\footnotesize] (nc0F11Fe) at (2.25,-1.05) {0F11F.};
\node[hn,font=\ttfamily\footnotesize] (nceF1eF1) at (0,-2.1) {.F1.F1};
\node[hn,font=\ttfamily\footnotesize] (nc0F1eFe) at (1.5,-2.1) {0F1.F.};
\node[hn,font=\ttfamily\footnotesize] (nc0Fe1Fe) at (3,-2.1) {0F.1F.};
\node[hn,font=\ttfamily\footnotesize] (nc1F0eF0) at (5.7,-1.05) {1F0.F0};
\node[hn,font=\ttfamily\footnotesize] (nc1F00Fe) at (7.2,-1.05) {1F00F.};
\node[hn,font=\ttfamily\footnotesize] (nceF0eF0) at (4.95,-2.1) {.F0.F0};
\node[hn,font=\ttfamily\footnotesize] (nc1F0eFe) at (6.45,-2.1) {1F0.F.};
\node[hn,font=\ttfamily\footnotesize] (nc1Fe0Fe) at (7.95,-2.1) {1F.0F.};
\draw[hp] (nceF00F1)--(nceF0eF1);
\draw[ho] (nceF00F1)--(nceFe0F1);
\draw[ho] (nc0Fe0F1)--(nceFe0F1);
\draw[hp] (nc0Fe0F1)--(nc0Fe0Fe);
\draw[hp] (nceF11F0)--(nceF1eF0);
\draw[ho] (nceF11F0)--(nceFe1F0);
\draw[ho] (nc1Fe1F0)--(nceFe1F0);
\draw[hp] (nc1Fe1F0)--(nc1Fe1Fe);
\draw[hp] (nc0F1eF1)--(nceF1eF1);
\draw[ho] (nc0F1eF1)--(nc0F1eFe);
\draw[ho] (nc0F11Fe)--(nc0F1eFe);
\draw[hp] (nc0F11Fe)--(nc0Fe1Fe);
\draw[hp] (nc1F0eF0)--(nceF0eF0);
\draw[ho] (nc1F0eF0)--(nc1F0eFe);
\draw[ho] (nc1F00Fe)--(nc1F0eFe);
\draw[hp] (nc1F00Fe)--(nc1Fe0Fe);
\end{tikzpicture}}

\begin{document}

\title[The $k$-cut complexes of circular and M\"obius ladders]{The $k$-cut complexes of circular\\ and M\"obius ladders}

\author{Anshu Agarwal, Biplab Basak,  Utkarsh Dubey, and Debolina Ghosh}

 \address{Department of Mathematics, Indian Institute of Technology Delhi, New Delhi, 110016, India}
\email{\url{maz228084@maths.iitd.ac.in} (A. Agarwal), \url{biplab@iitd.ac.in} (B. Basak), \url{mt6221045@iitd.ac.in} (U. Dubey), \url{maz258290@maths.iitd.ac.in} (D.Ghosh)}

\date{\today}

\begin{abstract}
The $k$-cut complex $\Delta_k(G)$ of a graph $G$ is the simplicial complex whose facets are the complements of the sets of $k$ vertices that induce disconnected subgraphs. We determine its homotopy type for the circular ladders $CL_n$ and the M\"obius ladders $M_{2n}$. For $n\ge 5$ and $3\le k\le 2n-5$ the complex $\Delta_k$ is homotopy equivalent to a wedge of spheres of dimension $2n-k-1$, and the number of spheres is $\binom{2n-1}{k-1}-c_k+b_{k+1}$, where $c_k$ is the number of connected sets of $k$ vertices and $b_{k+1}$ is the number of $2$-connected sets of $k+1$ vertices. The proof applies discrete Morse theory to the Alexander dual. We cut the dual into layers according to the size and the connectivity of vertex sets, and on each layer we construct an acyclic matching whose critical cells are disconnected sets. The two families of ladders are treated together. They differ only through a parity property, which separates the bipartite ladders from the others. The same method, in a simpler form, gives a proof of the homotopy type of $\Delta_k$ of the $2\times m$ grid that does not use shellability.
\end{abstract}


\maketitle

\section{Introduction}\label{sec:intro}

Let $G$ be a finite simple graph with vertex set $V$, and let $k\ge 2$. The \emph{$k$-cut complex} $\Delta_k(G)$ is the simplicial complex on $V$ whose facets are the sets $V\sm S$, where $S$ runs through the $k$-subsets of $V$ for which the induced subgraph $G[S]$ is disconnected. Cut complexes were introduced by Bayer, Denker, Jeli\'c Milutinovi\'c, Rowlands, Sundaram and Xue~\cite{BDJRSX-cut}, together with the total cut complexes~\cite{BDJRSX-total}. The case $k=2$ is the motivating one: $\Delta_2(G)$ is the Alexander dual of the clique complex of $G$, and the theorems of Fr\"oberg~\cite{Froberg} and of Eagon and Reiner~\cite{EagonReiner} show that it is shellable if and only if $G$ is chordal; see~\cite[Section~1]{BDJRSX-cut}. For larger $k$ one asks how the topology of $\Delta_k(G)$ reflects the connectivity of $G$.

Bayer et al.~\cite{BDJRSX-cut} determined the homotopy types of the cut complexes of trees, cycles, complete multipartite graphs and prisms $K_n\times K_2$, and showed that $\Delta_2(G)$ is a wedge of $|E(G)|-|V(G)|+1$ spheres of dimension $|V(G)|-4$ whenever $G$ is connected, triangle-free and not a tree~\cite[Theorem~6.4]{BDJRSX-cut}. In a second paper, Bayer, Denker, Jeli\'c Milutinovi\'c, Sundaram and Xue~\cite{BDJSX-II} studied squared paths and grid graphs. For grids they proved that $\Delta_3$ is shellable and that $\Delta_4$ is a wedge of spheres, and they conjectured that $\Delta_k$ of the $m\times n$ grid is shellable for $3\le k\le mn-3$~\cite[Conjecture~5.9]{BDJSX-II}. Chandrakar, Hazra, Rout and Singh~\cite{CHRS} proved this conjecture for grids with two rows. The shellability of $3$-cut complexes has also been studied for squared cycles~\cite{CSV}, for powers of cycles~\cite{CS} and for hexagonal grids~\cite{Chandrakar}.

In this paper we study the two families of cubic graphs that are obtained by closing a $2\times n$ grid into a ring: the \emph{circular ladders} $CL_n=C_n\square K_2$ and the \emph{M\"obius ladders} $M_{2n}$. Agarwal and Basak~\cite{AgarwalBasak} determined the homotopy types of the independence complexes and the perfect matching complexes of these graphs, and suggested studying further complexes associated with them, the cut complex among them~\cite[Problem~26]{AgarwalBasak}.

\subsection{Main results}

\begin{figure}[ht]
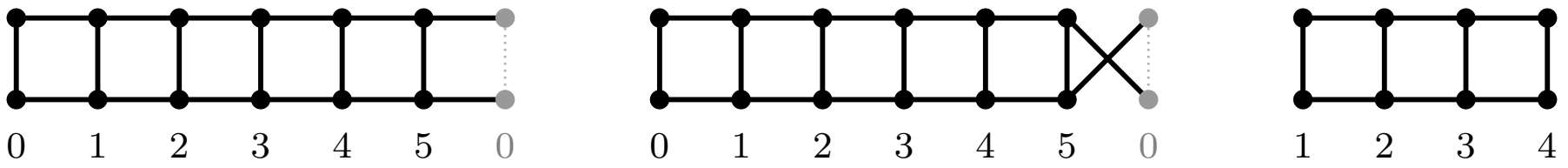

\centering
\figCL\qquad\figM\qquad\figGrid
\caption{The circular ladder $CL_6=\G 06$, the M\"obius ladder $M_{12}=\G 16$ and the grid $G_{2\times 4}$. Row $0$ is at the bottom. For the ladders, column $0$ is drawn again in grey on the right, to show the two seam edges.}
\label{fig:ladders}
\end{figure}

Let $n\ge 2$ and $t\in\{0,1\}$. The graph $\G tn$ has the $2n$ vertices $(i,\varepsilon)$ with $i\in\Zn$ and $\varepsilon\in\{0,1\}$. Its edges are the \emph{rungs} $(i,0)(i,1)$, the \emph{rails} $(i,\varepsilon)(i+1,\varepsilon)$ for $0\le i\le n-2$, and the two \emph{seam edges} $(n-1,\varepsilon)(0,\varepsilon+t)$, where the second coordinate is read modulo $2$. Thus $\G 0n$ is the circular ladder $CL_n$ and $\G 1n$ is the M\"obius ladder $M_{2n}$; see Figure~\ref{fig:ladders}. We put
\[
\mu\in\{0,1\},\qquad \mu\equiv n+t\pmod 2 .
\]
The graph $\G tn$ is bipartite if and only if $\mu=0$ (Lemma~\ref{lem:colours}). So $CL_n$ is bipartite exactly when $n$ is even, and $M_{2n}$ exactly when $n$ is odd.

For a graph $G$ with $N$ vertices and for $k\ge 3$, let $c_k(G)$ be the number of $k$-subsets of $V(G)$ that induce connected subgraphs, let $b_{k+1}(G)$ be the number of $(k+1)$-subsets that induce $2$-connected subgraphs, and put
\begin{equation}\label{eq:beta}
\beta_k(G)=\binom{N-1}{k-1}-c_k(G)+b_{k+1}(G).
\end{equation}
We write $\bigvee_mS^d$ for a wedge of $m$ spheres of dimension $d$; for $m=0$ it is a point.

\begin{theorem}\label{thm:ladders}
Let $n\ge 5$, $t\in\{0,1\}$ and $G=\G tn$. Then
\[
\Delta_k(G)\simeq\bigvee_{\beta_k(G)}S^{2n-k-1}\qquad\text{for }3\le k\le 2n-5 .
\]
\end{theorem}

The method also applies to the grid $G_{2\times m}$, where it is much simpler.

\begin{theorem}\label{thm:grid}
Let $m\ge 3$ and $3\le k\le 2m-2$. Then
\[
\Delta_k(G_{2\times m})\simeq\bigvee_{\beta_k(G_{2\times m})}S^{2m-k-1},
\]
where $b_{k+1}(G_{2\times m})=m-\frac{k-1}{2}$ if $k$ is odd and $b_{k+1}(G_{2\times m})=0$ if $k$ is even.
\end{theorem}

Table~\ref{tab:numbers} lists the numbers $\beta_k(\G tn)$ for $n\in\{5,6,7\}$.

\begin{table}[ht]
\centering\small
\begin{tabular}{lccccccc}
\toprule
& $k=3$ & $k=4$ & $k=5$ & $k=6$ & $k=7$ & $k=8$ & $k=9$\\\midrule
$CL_5$ & $11$ & $31$ & $39$ & & & & \\
$M_{10}$ & $11$ & $29$ & $41$ & & & & \\
$CL_6$ & $25$ & $99$ & $218$ & $250$ & $162$ & & \\
$M_{12}$ & $25$ & $99$ & $216$ & $252$ & $144$ & & \\
$CL_7$ & $43$ & $209$ & $582$ & $1030$ & $1259$ & $981$ & $370$\\
$M_{14}$ & $43$ & $209$ & $582$ & $1028$ & $1261$ & $953$ & $384$\\
\bottomrule
\end{tabular}
\medskip
\caption{The number $\beta_k(\G tn)$ of spheres in $\Delta_k(\G tn)$ for $3\le k\le 2n-5$; the spheres have dimension $2n-k-1$. Of these graphs, $M_{10}$, $CL_6$ and $M_{14}$ are bipartite.}
\label{tab:numbers}
\end{table}

We add some comments on the two theorems.

\smallskip\noindent\emph{Dimensions.} The complex $\Delta_k(G)$ on $N$ vertices is pure of dimension $N-k-1$, so the spheres in Theorems~\ref{thm:ladders} and~\ref{thm:grid} are top-dimensional. This is the homotopy type of a shellable complex, but our arguments do not show shellability; see Section~\ref{sec:shell}. The case $k=2$ behaves differently. The ladders with $n\ge 4$ are connected, triangle-free and not trees, so~\cite[Theorem~6.4]{BDJRSX-cut} gives $\Delta_2(\G tn)\simeq\bigvee_{n+1}S^{2n-4}$, one dimension below the top.

\smallskip\noindent\emph{Bipartite and non-bipartite ladders.} For each $n$ exactly one of $CL_n$ and $M_{2n}$ is bipartite. We have $\beta_k(CL_n)=\beta_k(M_{2n})$ for $k\le n-2$ and $\beta_{n-1}(CL_n)=\beta_{n-1}(M_{2n})+2$ (Proposition~\ref{prop:betacompare}). In the proof of Theorem~\ref{thm:ladders} the two families are treated in the same way until the last step, where the parity of $k+\mu$ decides which of two arguments applies.

\smallskip\noindent\emph{The grid.} The homotopy equivalence in Theorem~\ref{thm:grid} is not new. Chandrakar, Hazra, Rout and Singh~\cite{CHRS} proved that $\Delta_k(G_{2\times m})$ is shellable for $3\le k\le 2m-3$, the case $k=2m-2$ is~\cite[Proposition~5.1]{BDJSX-II}, and a pure shellable complex is homotopy equivalent to a wedge of spheres of its dimension~\cite{Bjorner}. Our proof does not use shellability and gives the number of spheres in the form~\eqref{eq:beta}. We include it because the argument for the ladders is built on it.

\smallskip\noindent\emph{Other values of $k$.} Theorem~\ref{thm:ladders} does not cover $k\in\{2n-4,2n-3,2n-2\}$. These values are discussed in Section~\ref{sec:remaining}. For instance, $\Delta_{2n-3}(G)$ is the neighbourhood complex of $G$, and for the bipartite ladders with $n\in\{5,6\}$ the complex $\Delta_{2n-4}$ has homology in two different degrees.

\subsection{The method}

We work with the Alexander dual $K_k$ of $\Delta_k(G)$. It consists of the sets with fewer than $k$ vertices, the connected $k$-sets and the $2$-connected $(k+1)$-sets (Lemma~\ref{lem:shape}). If we put $\kappa(X)=2$ for $2$-connected sets $X$, $\kappa(X)=1$ for the other connected sets with at least three elements, and $\kappa(X)=0$ otherwise, this means that $K_k=\{X:|X|-\kappa(X)\le k-1\}$, and so $K_3\subseteq K_4\subseteq\cdots$. The difference $R_k=K_{k+1}\sm K_k$, which we call a \emph{layer}, consists of the disconnected $k$-sets, the connected $(k+1)$-sets with a cut vertex, and the $2$-connected $(k+2)$-sets. Most of the paper is the construction, on every layer, of an acyclic matching in the sense of discrete Morse theory whose critical cells are disconnected sets. Theorem~\ref{thm:reduction} shows that such matchings give Theorems~\ref{thm:ladders} and~\ref{thm:grid}: the dual $K_k$ is then a wedge of $(k-2)$-spheres whose number is an Euler characteristic, and Alexander duality together with simple connectivity carries this over to $\Delta_k(G)$.

On the grid a single rule gives the matching: delete the neighbour, in the next column, of the vertex in the first column that contains only one vertex of the set (Section~\ref{sec:grid}). On a ladder, a cell with enough empty columns can be read inside a grid, and the grid rule applies to it (Section~\ref{sec:ring}). The other cells go almost all the way around the ring. Their structure is governed by the stretches of full columns between consecutive columns with one vertex, which we call gaps. A gap is perfect if its two end vertices are at odd distance along it. A statistic $P$, which counts perfect gaps and empty columns, never decreases when a vertex is deleted (Section~\ref{sec:gaps}). Below the largest value of $P$ there is enough room to imitate the grid rule (Section~\ref{sec:low}). At the largest value the cells are rigid, and here bipartiteness enters: around a ladder, the number of perfect gaps is congruent to $\mu$ modulo $2$. If $k\equiv\mu$, the rigid cells are matched along a spanning tree of an auxiliary graph. If $k\not\equiv\mu$, they are matched by a rule whose lower cells have only one upper cover (Section~\ref{sec:top}).

Section~\ref{sec:prelim} collects background. Section~\ref{sec:dual} sets up the layers and reduces both theorems to the existence of the matchings. Section~\ref{sec:final} compares the two families, discusses the remaining values of $k$, asks about shellability, and describes the computer checks. The ladders $CL_6$ and $M_{12}$ with $k=6$ are our running examples; they differ only in the parity of $k+\mu$.

\section{Preliminaries}\label{sec:prelim}

\subsection{Graphs and ladders}\label{sec:graphs}

All graphs are finite and simple. For a graph $G$ and $S\subseteq V(G)$, we write $G[S]$ for the induced subgraph on $S$. The set $S$ is \emph{connected} if $G[S]$ is connected; the empty set and the singletons are connected. A vertex $v$ of a connected set $S$ is a \emph{cut vertex} of $S$ if $S\sm\{v\}$ is disconnected, and $S$ is \emph{$2$-connected} if $|S|\ge 3$, $S$ is connected and $S$ has no cut vertex. We write $N(u)$ for the set of neighbours of a vertex $u$.

The first coordinate of a vertex $(i,\varepsilon)$ of $\G tn$ is its \emph{column}, and the second is its \emph{row}. The grid $G_{2\times m}$ has the vertices $(i,\varepsilon)$ with $1\le i\le m$ and $\varepsilon\in\{0,1\}$, the rungs $(i,0)(i,1)$, and the rails $(i,\varepsilon)(i+1,\varepsilon)$ for $1\le i\le m-1$. For $n\ge 3$ the ladders are cubic. A \emph{square} of $\G tn$ or of $G_{2\times m}$ is the set of the four vertices in two consecutive columns; for a ladder, the columns $n-1$ and $0$ are also consecutive.

For $n\ge 5$ the ladder $\G tn$ has no triangles, and its only cycles of length $4$ are its $n$ squares. Indeed, a cycle of length at most $4$ cannot wind around a ring of five or more columns, so it lies in at most three consecutive columns; these induce a copy of $G_{2\times 3}$ (see Lemma~\ref{lem:arc}), and in a grid the cycles of length at most $4$ are the squares. Every grid has the same two properties.

The \emph{colour} of the vertex $(i,\varepsilon)$ of $\G tn$ is $(i+\varepsilon)\bmod 2$.

\begin{lemma}\label{lem:colours}
Let $n\ge 2$ and $G=\G tn$.
\begin{enumerate}
\item Every rung and every rail joins two vertices of different colours. For $0\le i\le n-2$, two vertices of different colours in the columns $i$ and $i+1$ are joined by a rail.
\item The two seam edges join vertices of different colours if $\mu=0$, and vertices of the same colour if $\mu=1$.
\item The graph $G$ is bipartite if and only if $\mu=0$.
\end{enumerate}
\end{lemma}

\begin{proof}
(a) A rung joins the colours $i$ and $i+1$, and a rail joins the colours $i+\varepsilon$ and $i+1+\varepsilon$, modulo $2$. Two vertices of different colours in the columns $i$ and $i+1$ lie in the same row, so they are joined by a rail.

(b) The seam edge $(n-1,\varepsilon)(0,\varepsilon+t)$ joins the colours $n-1+\varepsilon$ and $\varepsilon+t$, whose difference $n-1-t$ is congruent to $\mu+1$ modulo $2$.

(c) If $\mu=0$, the colouring is proper by (a) and (b). If $\mu=1$, the path $(0,0),(1,0),\dots,(n-1,0)$, followed by a seam edge to $(0,t)$ and, if $t=1$, by the rung to $(0,0)$, is a closed walk of odd length $n+t$.
\end{proof}

\subsection{Simplicial complexes}

A \emph{simplicial complex} $K$ on a finite set $V$ is a family of subsets of $V$, its \emph{faces}, that is closed under taking subsets. A face with $d+1$ elements has \emph{dimension} $d$, the maximal faces are the \emph{facets}, and $K$ is \emph{pure} if all facets have the same dimension. The \emph{void} complex has no faces; every other complex contains the empty face. We do not distinguish between a complex and its geometric realisation. A complex $K$ is a \emph{cone} with apex $v$ if $\{v\}\in K$ and $\sigma\cup\{v\}\in K$ for every $\sigma\in K$; cones are contractible.

We write $\Hr_*$ and $\Hr^*$ for reduced homology and cohomology with integer coefficients, and
\[
\chir(K)=\sum_{\sigma\in K}(-1)^{|\sigma|-1}
\]
for the reduced Euler characteristic, to which the empty face contributes $-1$. It is a homotopy invariant, it is $-1$ plus the alternating sum of the numbers of cells for a CW complex, and $\chir\big(\bigvee_\gamma S^d\big)=(-1)^d\gamma$.

For a simplicial complex $K$ on $V$ with $V\notin K$, the \emph{Alexander dual} is $K^\vee=\{\sigma\subseteq V: V\sm\sigma\notin K\}$.

\begin{theorem}[combinatorial Alexander duality; see {\cite{BjornerTancer}}]\label{thm:alexander}
Let $K$ be a simplicial complex on a set $V$ of $N$ elements with $V\notin K$. Then $\Hr_i(K)\cong\Hr^{N-i-3}(K^\vee)$ for all $i$.
\end{theorem}

We also use three standard facts from homotopy theory.
\begin{enumerate}[label=\textup{(H\arabic*)}]
\item\label{H1} If a simplicial complex on $V$ contains every subset of $V$ with at most $d+1$ elements, then it is $(d-1)$-connected. Indeed, its $d$-skeleton is that of a simplex, and the inclusion of the $d$-skeleton of a CW complex induces isomorphisms on $\pi_i$ for $i<d$~\cite[Corollary~4.12]{Hatcher}.
\item\label{H2} Let $d\ge 1$. A $(d-1)$-connected CW complex of dimension at most $d$ is homotopy equivalent to a wedge of $d$-spheres. For $d=1$ this says that a connected graph is homotopy equivalent to a wedge of circles. For $d\ge 2$ it follows from \ref{H3}: the reduced homology vanishes below degree $d$ by the Hurewicz theorem and above degree $d$ for dimension reasons, and it is free in degree $d$ because there are no cells of dimension $d+1$.
\item\label{H3} Let $d\ge 2$. A simply connected CW complex $Y$ whose reduced homology is free abelian and concentrated in degree $d$ is homotopy equivalent to a wedge of $d$-spheres. Indeed, $Y$ is $(d-1)$-connected and $\pi_d(Y)\cong H_d(Y)$ by the Hurewicz theorem~\cite[Theorem~4.32]{Hatcher}. Maps $S^d\to Y$ representing a basis of $H_d(Y)$ define a map from a wedge of $d$-spheres to $Y$ that induces isomorphisms on homology, and this map is a homotopy equivalence by~\cite[Corollary~4.33]{Hatcher}.
\end{enumerate}

\subsection{Discrete Morse theory}\label{sec:dmt}

We use Forman's discrete Morse theory~\cite{Forman} in the language of acyclic matchings, which goes back to Chari~\cite{Chari}; see~\cite[Chapter~11]{Kozlov}. We need it for sets of faces that are not complexes and for some auxiliary families, so we state the definitions for a finite set $\cC$ together with a relation $\cov$ on $\cC$. If $Y\cov X$, we say that $X$ \emph{covers} $Y$, that $X$ is an \emph{upper cover} of $Y$ and that $Y$ is a \emph{lower cover} of $X$. For a family $\cC$ of finite sets, $Y\cov X$ always means that $Y\subset X$ and $|X\sm Y|=1$, except in Sections~\ref{sec:interval} and~\ref{sec:pzero}, where the relation is reversed. On a subfamily this is the restriction of the relation on the whole family.

\begin{definition}\label{def:matching}
A \emph{matching} on $\cC$ is a set $M$ of pairs $(Y,X)$ with $Y\cov X$ such that every element of $\cC$ lies in at most one pair. In a pair $(Y,X)$, the element $Y$ is the \emph{lower partner} and $X$ the \emph{upper partner}. Elements that lie in no pair are \emph{critical}. A \emph{gradient path} of $M$ is a sequence $Y_0,X_0,Y_1,X_1,\dots$ of elements of $\cC$ such that $(Y_i,X_i)\in M$, $Y_{i+1}\cov X_i$ and $Y_{i+1}\ne Y_i$ for all $i$. It is \emph{closed} if $Y_r=Y_0$ for some $r\ge 1$, and $M$ is \emph{acyclic} if it has no closed gradient path.
\end{definition}

\begin{theorem}[Forman~\cite{Forman}; see {\cite[Theorem~11.13]{Kozlov}}]\label{thm:forman}
Let $K$ be a simplicial complex and let $M$ be an acyclic matching on the set of non-empty faces of $K$. Then $K$ is homotopy equivalent to a CW complex with exactly one cell of dimension $d$ for each critical face of dimension $d$.
\end{theorem}

Together with \ref{H1} and \ref{H2}, this gives the form in which we use the matchings.

\begin{proposition}\label{prop:engine}
Let $d\ge 1$, and let $K$ be a simplicial complex on $V$ that contains every subset of $V$ with at most $d+1$ elements. If there is an acyclic matching on the non-empty faces of $K$ whose critical faces all have dimension at most $d$, then $K\simeq\bigvee_\gamma S^d$ with $\gamma=(-1)^d\chir(K)$.
\end{proposition}

\begin{proof}
By Theorem~\ref{thm:forman}, $K$ is homotopy equivalent to a CW complex $Y$ of dimension at most $d$, and $Y$ is $(d-1)$-connected by \ref{H1}. By \ref{H2}, $Y\simeq\bigvee_\gamma S^d$ for some $\gamma$, and then $\chir(K)=(-1)^d\gamma$.
\end{proof}

Acyclic matchings will be assembled from pieces with the help of three lemmas. The first is the patchwork theorem~\cite[Theorem~11.10]{Kozlov}, also known as the cluster lemma~\cite[Chapter~4]{Jonsson}. The other two are also standard. We include the short proofs.

\begin{lemma}[patchwork]\label{lem:patchwork}
Let $\ell\colon\cC\to Q$ be a map to a partially ordered set such that $\ell(Y)\le\ell(X)$ whenever $Y\cov X$. For each $q\in Q$ let $M_q$ be an acyclic matching on $\ell^{-1}(q)$. Then $M=\bigcup_qM_q$ is an acyclic matching on $\cC$, and its critical elements are those of the matchings $M_q$.
\end{lemma}

\begin{proof}
The fibres of $\ell$ are disjoint, so $M$ is a matching with the stated critical elements. Partners have the same label, and $\ell(Y_{i+1})\le\ell(X_i)=\ell(Y_i)$ along a gradient path, so the labels never increase. On a closed gradient path they are therefore constant, and the path is a closed gradient path of one of the matchings $M_q$.
\end{proof}

When we apply Lemma~\ref{lem:patchwork}, we say that we \emph{sort} $\cC$ by $\ell$, and we call the fibres of $\ell$ \emph{groups}. If $\cC=\cC'\sqcup\cC''$ and every lower cover in $\cC$ of an element of $\cC'$ lies in $\cC'$, we say that $\cC$ \emph{splits} into $\cC'$ and $\cC''$; this is the case $Q=\{0<1\}$, with $\ell=0$ on $\cC'$ and $\ell=1$ on $\cC''$.

\begin{lemma}[unique upper covers]\label{lem:private}
Let $M$ be a matching on $\cC$ such that every lower partner has exactly one upper cover in $\cC$. Then $M$ is acyclic.
\end{lemma}

\begin{proof}
Let $Y_0,X_0,Y_1,X_1$ be the beginning of a gradient path. Both $X_0$ and $X_1$ cover $Y_1$, so $X_1=X_0$, and then $X_0$ is the partner of both $Y_0$ and $Y_1\ne Y_0$, which is impossible. Hence no gradient path contains two pairs, and none is closed.
\end{proof}

\begin{lemma}[cone over a graph]\label{lem:cone}
Let $U$ be a finite set, $W\subseteq U$, and $\Gamma$ a connected graph with vertex set $W$. Let $\cC$ consist of $U$, of the sets $U\sm\{w\}$ with $w\in W$, and of the sets $U\sm\{w,w'\}$ for the edges $ww'$ of $\Gamma$. Choose a spanning tree of $\Gamma$ with root $w_0$, write $\pi(w)$ for the parent of a vertex $w\ne w_0$, and let $M$ consist of the pairs
\[
\big(U\sm\{w_0\},\,U\big)\qquad\text{and}\qquad\big(U\sm\{w,\pi(w)\},\,U\sm\{w\}\big)\quad(w\in W\sm\{w_0\}).
\]
Then $M$ is an acyclic matching on $\cC$. Its critical elements are the sets $U\sm\{w,w'\}$ for the edges $ww'$ of $\Gamma$ that are not in the tree.
\end{lemma}

\begin{proof}
Every set $U\sm\{w\}$ lies in exactly one pair, and different vertices $w\ne w_0$ use different tree edges $w\pi(w)$; so $M$ is a matching with the stated critical elements. A gradient path that starts with the pair $(U\sm\{w_0\},U)$ continues to a set $U\sm\{w\}$ with $w\ne w_0$, which is an upper partner, and so it stops. A gradient path that starts with $\big(U\sm\{w,\pi(w)\},U\sm\{w\}\big)$ continues to a set $U\sm\{w,z\}$ with $z\ne\pi(w)$, and this set is a lower partner only if $w=\pi(z)$. Thus the depth in the tree of the removed vertex strictly increases along a gradient path, and no gradient path is closed.
\end{proof}

\section{The Alexander dual and its layers}\label{sec:dual}

In this section we describe the Alexander dual of $\Delta_k(G)$, cut it into layers, and show that Theorems~\ref{thm:ladders} and~\ref{thm:grid} follow once every layer carries a suitable acyclic matching. Throughout Sections~\ref{sec:dual}--\ref{sec:top}, $G$ is either a grid $G_{2\times m}$ with $m\ge 1$ or a ladder $\G tn$ with $n\ge 5$. We write $V=V(G)$ and $N=|V|$. The columns of a ladder are indexed by $\Zn$, and two columns are \emph{consecutive} if their indices differ by $1$ in $\Zn$.

\subsection{Words and arcs}\label{sec:words}

\begin{figure}[ht]
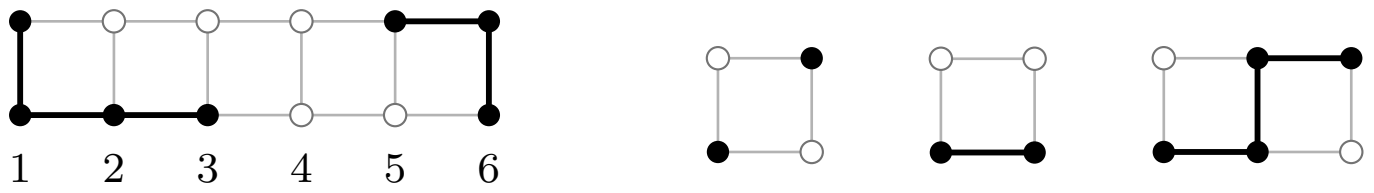

\centering
\figWord\hspace{3.2em}\figJa\hspace{1.8em}\figJb\hspace{1.8em}\figJc
\caption{Left: the set $\w{F00.1F}$ in $G_{2\times 6}$. In all pictures the vertices of the set are black and the edges of the induced subgraph are thick. Right: the two columns of $\w{01}$ form a junction; those of $\w{00}$ do not; in $\w{0F1}$ the full column is adjacent to both lone vertices.}
\label{fig:words}
\end{figure}

A column is \emph{full} in a set $X\subseteq V$ if both of its vertices lie in $X$, \emph{single} if exactly one of them does, and \emph{empty} otherwise. The vertex of $X$ in a single column is its \emph{lone vertex}. We record $X$ by a \emph{word} with one letter for each column, in the order of the columns: $\w F$ for a full column, $\w 0$ or $\w 1$ for a single column whose lone vertex lies in row $0$ or row $1$, and $\w .$ for an empty column. Exponents denote repetition, so that $\w F^2\w 0^3=\w{FF000}$, and the letter $\rho$ always stands for $\w 0$ or $\w 1$. Two consecutive columns form a \emph{junction} of $X$ if both are single in $X$ and their lone vertices are not adjacent. See Figure~\ref{fig:words}.

A ladder has no first column, and the seam of a M\"obius ladder exchanges the two rows. Both difficulties disappear when one looks at only a part of the ring. An \emph{arc} is a sequence $A=(a,a+1,\dots,a+\ell-1)$ of $\ell$ consecutive columns of a ladder, where $1\le\ell\le n$; we also write $A=[a,a+\ell-1]$. The arc \emph{passes the seam} if it contains the column $n-1$ directly followed by the column $0$. We write $V(A)$ for the set of vertices in the columns of $A$, and $\langle A\rangle$ for the graph on $V(A)$ whose edges are the rungs in $A$ and the edges of $G$ between two columns that follow each other in $A$. If $\ell\le n-1$, then $\langle A\rangle=G[V(A)]$; if $\ell=n$, then $\langle A\rangle$ is $G$ without the two edges between the last and the first column of $A$. For a grid, an arc is an interval of columns $A$, and $\langle A\rangle=G[V(A)]$.

\begin{lemma}\label{lem:arc}
Let $A=(a_1,\dots,a_\ell)$ be an arc of $\G tn$. Define $\varphi_A(a_q,\varepsilon)=(q,\varepsilon)$ if $A$ does not pass the seam or the column $a_q$ comes before the seam in $A$, and $\varphi_A(a_q,\varepsilon)=(q,\varepsilon+t)$ if $a_q$ comes after the seam. Then $\varphi_A$ is an isomorphism from $\langle A\rangle$ onto $G_{2\times\ell}$.
\end{lemma}

\begin{proof}
The map is a bijection that sends rungs to rungs. Two columns $a_q$ and $a_{q+1}$ on the same side of the seam are joined by the two rails $(a_q,\varepsilon)(a_{q+1},\varepsilon)$, and both ends of a rail receive the same change of row. If $a_q=n-1$ and $a_{q+1}=0$, the two columns are joined by the seam edges $(n-1,\varepsilon)(0,\varepsilon+t)$, whose images are $(q,\varepsilon)$ and $(q+1,\varepsilon+2t)=(q+1,\varepsilon)$.
\end{proof}

So inside an arc a ladder looks like a grid; for the M\"obius ladder one exchanges the names of the two rows in the columns after the seam. To \emph{read} a set $X\subseteq V(A)$ \emph{along} $A$ means to pass to the set $\varphi_A(X)$ of $G_{2\times\ell}$, and the \emph{word of $X$ along $A$} is the word of $\varphi_A(X)$. Reading along $A$ preserves full, single and empty columns, and junctions between columns that follow each other in $A$; if $\ell\le n-1$, it also preserves connectivity.

\begin{lemma}\label{lem:conn}
Let $X\subseteq V$, and if $G$ is a ladder, assume that $X$ has an empty column.
\begin{enumerate}
\item $X$ is connected if and only if its non-empty columns are consecutive and $X$ has no junction.
\item $X$ is $2$-connected if and only if it is a \emph{full rectangle}, that is, it consists of $w$ consecutive full columns for some $w\ge 2$.
\end{enumerate}
\end{lemma}

Here ``consecutive'' means that the non-empty columns form an interval of columns, or an arc in the case of a ladder.

\begin{proof}
If $G$ is a ladder and the column $z$ is empty in $X$, then $X\subseteq V(A)$ for the arc $A=[z+1,z-1]$ with $n-1$ columns, and $G[V(A)]$ is a grid by Lemma~\ref{lem:arc}. So we may assume that $G$ is a grid. Every edge of a grid joins two vertices of the same column or of consecutive columns.

(a) Suppose that the non-empty columns are consecutive and that there is no junction. Each non-empty column is connected. Two consecutive non-empty columns are joined by an edge of $G[X]$: if one of them is full, it contains a neighbour of every vertex of the other, and if both are single, their lone vertices are adjacent. Hence $X$ is connected. Conversely, if an empty column lies between two non-empty ones, no edge joins the vertices on its two sides. If the columns $c$ and $c+1$ form a junction, no edge of $G[X]$ joins the vertices in the columns up to $c$ to those in the columns from $c+1$ on.

(b) Let $X$ consist of $w\ge 2$ consecutive full columns. Deleting one vertex leaves a set with one single column, hence without junction, and without new empty column; it is connected by (a). Conversely, let $X$ be $2$-connected. By (a) its non-empty columns are consecutive. Suppose that some column $c$ is single, with lone vertex $u$. If $c$ is neither the first nor the last non-empty column, then $X\sm\{u\}$ is disconnected by (a). Otherwise all neighbours of $u$ in $X$ lie in the one column next to $c$, so $u$ has exactly one neighbour $u'$ in $X$, and $u$ is isolated in $X\sm\{u'\}$, which has at least two vertices. Both cases contradict $2$-connectivity. So all non-empty columns are full, and there are at least two of them because $|X|\ge 3$.
\end{proof}

Sets without an empty column in a ladder go around the whole ring; they are studied in Section~\ref{sec:gaps}.

\subsection{The dual complex}

For $k\ge 2$ let
\[
K_k=K_k(G)=\{X\subseteq V:\ \text{every $k$-subset of $X$ is connected}\}.
\]
This is a simplicial complex. A set $\sigma$ is a face of $\Delta_k(G)$ if and only if $V\sm\sigma$ contains a disconnected $k$-set. Therefore $X\in K_k$ if and only if $V\sm X\notin\Delta_k(G)$, that is, $K_k$ is the Alexander dual of $\Delta_k(G)$.

\begin{lemma}\label{lem:shape}
Let $k\ge 3$, and assume that $k\le 2n-3$ if $G=\G tn$. Then $K_k$ consists of the sets with at most $k-1$ elements, the connected sets with $k$ elements, and the $2$-connected sets with $k+1$ elements.
\end{lemma}

\begin{proof}
A set with fewer than $k$ elements has no $k$-subset, and a $k$-set is its own only $k$-subset.

Let $|X|=k+1$. If $X$ is $2$-connected, all its $k$-subsets are connected. Conversely, suppose that $X\sm\{v\}$ is connected for every $v\in X$. If $X$ were disconnected, we could write $X=A\sqcup B$ with $A$ and $B$ non-empty and no edge between them, where $|A|\ge 2$ since $|X|\ge 3$; then $X\sm\{v\}$ would be disconnected for $v\in A$. So $X$ is connected, it has no cut vertex, and $|X|\ge 3$; that is, $X$ is $2$-connected.

Let $|X|=k+2$, and suppose that every $k$-subset of $X$ is connected. If some $v\in X$ had at most two neighbours in $X$, we could delete two vertices of $X\sm\{v\}$, among them all neighbours of $v$ in $X$, and $v$ would be isolated in the remaining $k$-set. Hence every vertex of $X$ has at least three neighbours in $X$. In a grid this is impossible for a vertex in the first non-empty column of $X$. In a ladder, where every vertex has degree $3$, it means that $X$ contains all neighbours of each of its vertices; since $G$ is connected, $X=V$ and $k=2n-2$, which we excluded. Since $K_k$ is a simplicial complex, it then contains no set with more than $k+2$ elements either.
\end{proof}

\subsection{Layers and cells}\label{sec:layers}

For $X\subseteq V$ put
\[
\kappa(X)=\begin{cases}2&\text{if $X$ is $2$-connected,}\\ 1&\text{if $|X|\ge 3$ and $X$ is connected but not $2$-connected,}\\ 0&\text{otherwise.}\end{cases}
\]
Lemma~\ref{lem:shape} says that, in its range of validity,
\begin{equation}\label{eq:Kkappa}
K_k=\{X\subseteq V:\ |X|-\kappa(X)\le k-1\}.
\end{equation}
In particular $K_3\subseteq K_4\subseteq\cdots$. For $k\ge 3$ we define the \emph{layer}
\[
R_k=R_k(G)=\{X\subseteq V:\ |X|-\kappa(X)=k\},
\]
so that $K_{k+1}=K_k\sqcup R_k$ whenever~\eqref{eq:Kkappa} holds for $k$ and for $k+1$. The elements of $R_k$ are called \emph{cells}, and there are three types of cells:
\begin{center}
\begin{tabular}{lll}
\toprule
type & description & number of vertices\\\midrule
D-cell & disconnected & $k$\\
A-cell & connected, with a cut vertex & $k+1$\\
B-cell & $2$-connected & $k+2$\\\bottomrule
\end{tabular}
\end{center}
For example, in the grid $G_{2\times 4}$ the sets $\w{FFF.}$, $\w{0FF.}$ and $\w{01F.}$ are a B-cell, an A-cell and a D-cell of $R_4$, each obtained from the previous one by deleting a vertex. Subsets of $R_k$ carry the relation $Y\cov X$ of Section~\ref{sec:dmt}. The next lemma describes it.

\begin{lemma}\label{lem:layerfaces}
Let $X\in R_k$ and $v\in X$.
\begin{enumerate}
\item If $X$ is a D-cell, then $X\sm\{v\}\notin R_k$.
\item If $X$ is an A-cell, then $X\sm\{v\}\in R_k$ if and only if $v$ is a cut vertex of $X$; in this case $X\sm\{v\}$ is a D-cell.
\item If $X$ is a B-cell, then $X\sm\{v\}\in R_k$ if and only if $X\sm\{v\}$ is not $2$-connected; in this case $X\sm\{v\}$ is an A-cell.
\end{enumerate}
So in every relation $Y\cov X$ between cells, either $Y$ is a D-cell and $X$ an A-cell, or $Y$ is an A-cell and $X$ a B-cell.
\end{lemma}

\begin{proof}
The set $Y=X\sm\{v\}$ lies in $R_k$ if and only if $\kappa(Y)=|Y|-k$. For a D-cell this number is $-1$. For an A-cell it is $0$, and $\kappa(Y)=0$ means that $Y$ is disconnected. For a B-cell it is $1$; here $Y$ is connected with $|Y|\ge 4$, and $\kappa(Y)=1$ means that $Y$ is not $2$-connected.
\end{proof}

\begin{definition}\label{def:matchable}
A set $\cC\subseteq R_k$ is \emph{matchable} if there is an acyclic matching on $\cC$ whose critical elements are all D-cells.
\end{definition}

In other words, every A-cell and every B-cell of $\cC$ has to be matched inside $\cC$, without creating a closed gradient path. By Lemma~\ref{lem:patchwork}, if $\cC$ splits into two matchable sets, or if $\cC$ can be sorted into matchable groups, then $\cC$ is matchable. All matchings in Sections~\ref{sec:grid}--\ref{sec:top} are built in this way from small pieces.

\subsection{From layers to the homotopy type}

The complex $K_k$ is the union of $K_3$ and the layers $R_3,\dots,R_{k-1}$. We first deal with $K_3$.

\begin{lemma}\label{lem:K3}
There is an acyclic matching on the non-empty faces of $K_3$ whose critical faces have dimension at most $1$.
\end{lemma}

\begin{proof}
The graph $G$ has no triangles, and its cycles of length $4$ are the squares (Section~\ref{sec:graphs}). By Lemma~\ref{lem:shape}, the faces of $K_3$ with three elements are therefore the paths $\{a,b,c\}$ with \emph{centre} $b$, where $a$ and $c$ are distinct neighbours of $b$, and the faces with four elements are the squares. A path lies in at most one square, and it lies in one exactly when its centre and one of its ends form a rung.

We remove all these faces by a sequence of pairs $(\sigma_1,\tau_1),(\sigma_2,\tau_2),\dots$ with $\sigma_i\cov\tau_i$, such that $\tau_i$ is the only face that properly contains $\sigma_i$ and has not been removed before. Such a sequence is an acyclic matching: if a gradient path contains the pair $(\sigma_i,\tau_i)$ followed by $(\sigma_{i'},\tau_{i'})$, then $\sigma_{i'}\cov\tau_i$ and $\tau_i\ne\tau_{i'}$, so $\tau_i$ was removed before $\sigma_{i'}$, that is, $i<i'$.

\emph{Paths in no square.} Let $\{a,b,c\}$ be a path with centre $b$ that lies in no square. Then $a$ and $c$ lie in the two columns next to the column of $b$, and $b$ is their only common neighbour. Hence $\{a,b,c\}$ is the only face that properly contains $\{a,c\}$, and we take the pair $(\{a,c\},\{a,b,c\})$. Different paths of this kind give different sets $\{a,c\}$, so these pairs can be taken in any order.

\emph{Squares.} Next we treat the squares one after another. Let $\{a,b,c,d\}$ be a square with rungs $ab$ and $cd$ and rails $ac$ and $bd$. Its four $3$-subsets are paths, and they lie in no other square. We take, in this order, the pairs
\[
\big(\{a,b,c\},\{a,b,c,d\}\big),\qquad\big(\{b,c\},\{b,c,d\}\big),\qquad\big(\{b,d\},\{a,b,d\}\big),\qquad\big(\{a,d\},\{a,c,d\}\big).
\]
For the first pair, the square is the only face that properly contains $\{a,b,c\}$. For the second, the only common neighbours of $b$ and $c$ are $a$ and $d$, so the faces that properly contain $\{b,c\}$ are $\{a,b,c\}$, $\{b,c,d\}$ and the square. For the third, the faces that properly contain the rail $\{b,d\}$ are the square, its subsets $\{a,b,d\}$ and $\{b,c,d\}$, and at most two paths in no square, which were removed in the first step. The fourth pair is treated like the second. The sets $\{b,c\}$, $\{b,d\}$ and $\{a,d\}$ lie in no other square, so different squares do not interfere. In the end no face with three or four elements is left.
\end{proof}

\begin{lemma}\label{lem:count}
Let $k\ge 3$, and assume that $k\le 2n-3$ if $G=\G tn$. Then $\chir(K_k)=(-1)^k\beta_k(G)$.
\end{lemma}

\begin{proof}
By Lemma~\ref{lem:shape} and the identity $\sum_{i=0}^{s}(-1)^i\binom Ni=(-1)^s\binom{N-1}s$,
\begin{align*}
\chir(K_k)&=\sum_{i=0}^{k-1}(-1)^{i-1}\binom Ni+(-1)^{k-1}c_k(G)+(-1)^kb_{k+1}(G)\\
&=(-1)^k\Big[\binom{N-1}{k-1}-c_k(G)+b_{k+1}(G)\Big].\qedhere
\end{align*}
\end{proof}

\begin{theorem}\label{thm:reduction}
Let $k\ge 3$, where $k\le 2m-2$ if $G=G_{2\times m}$ and $k\le 2n-3$ if $G=\G tn$. Suppose that the layers $R_3,\dots,R_{k-1}$ are matchable. Then:
\begin{enumerate}
\item $K_k\simeq\bigvee_{\beta_k(G)}S^{k-2}$;
\item $\Hr_i(\Delta_k(G))$ is free abelian of rank $\beta_k(G)$ for $i=N-k-1$, and zero for all other $i$;
\item if $N-k=2$, or if $\Delta_k(G)$ is simply connected, then $\Delta_k(G)\simeq\bigvee_{\beta_k(G)}S^{N-k-1}$.
\end{enumerate}
\end{theorem}

\begin{proof}
(a) By~\eqref{eq:Kkappa}, the set of non-empty faces of $K_k$ is the disjoint union of the set of non-empty faces of $K_3$ and the layers $R_3,\dots,R_{k-1}$. Give the faces of $K_3$ the label $2$ and the cells of $R_i$ the label $i$. A face with label $i$ lies in the complex $K_{i+1}$, so all its subsets have labels at most $i$. By Lemma~\ref{lem:patchwork}, the matching of Lemma~\ref{lem:K3}, together with matchings on the layers as in Definition~\ref{def:matchable}, is an acyclic matching on the non-empty faces of $K_k$. Its critical faces are faces of dimension at most $1$ and D-cells of the layers $R_i$ with $i\le k-1$, which have $i$ elements; so they have dimension at most $k-2$. Since $K_k$ contains all sets with at most $k-1$ elements, Proposition~\ref{prop:engine} with $d=k-2$ shows that $K_k$ is a wedge of $(-1)^k\chir(K_k)$ spheres of dimension $k-2$, and this number is $\beta_k(G)$ by Lemma~\ref{lem:count}.

(b) We have $N\ge k+2$, so $V\notin K_k$ by Lemma~\ref{lem:shape}. By Theorem~\ref{thm:alexander}, applied to $\Delta_k(G)$ and its dual $K_k$, we get $\Hr_i(\Delta_k(G))\cong\Hr^{N-i-3}(K_k)$, and by (a) the cohomology of $K_k$ is free of rank $\beta_k(G)$ in degree $k-2$ and zero otherwise.

(c) The complex $\Delta_k(G)$ has dimension $N-k-1$. If $N-k=2$, it is a graph, which is connected by (b), and \ref{H2} with $d=1$ applies. If $N-k\ge 3$ and $\Delta_k(G)$ is simply connected, then \ref{H3} applies with $d=N-k-1$. In both cases the number of spheres is the rank of the homology in degree $N-k-1$.
\end{proof}

Simple connectivity is automatic when $k$ is not too close to $N$.

\begin{lemma}\label{lem:simply}
Let $k$ be as in Theorem~\ref{thm:reduction}. Every subset of $V$ with at most $N-k-2$ elements is a face of $\Delta_k(G)$. In particular, $\Delta_k(G)$ is simply connected if $N-k\ge 5$.
\end{lemma}

\begin{proof}
If $|\sigma|\le N-k-2$, then $V\sm\sigma$ has at least $k+2$ elements, so $V\sm\sigma\notin K_k$ by Lemma~\ref{lem:shape}, which means that $\sigma\in\Delta_k(G)$. If $N-k\ge 5$, then $\Delta_k(G)$ contains all sets with at most three elements, and \ref{H1} with $d=2$ applies.
\end{proof}

So Theorems~\ref{thm:ladders} and~\ref{thm:grid} are reduced to the following statement.

\begin{theorem}\label{thm:layers}
\begin{enumerate}
\item For $m\ge 1$ and $k\ge 3$, the layer $R_k(G_{2\times m})$ is matchable.
\item For $n\ge 5$ and $3\le k\le 2n-6$, the layer $R_k(\G tn)$ is matchable.
\end{enumerate}
\end{theorem}

Part (a) is proved in Section~\ref{sec:grid}, and part (b) in Sections~\ref{sec:ring}--\ref{sec:top}.

\section{The \texorpdfstring{$2\times m$}{2 x m} grid}\label{sec:grid}

In this section $G=G_{2\times m}$ with $m\ge 1$, and $k\ge 3$. We prove Theorem~\ref{thm:layers}(a) and then Theorem~\ref{thm:grid}. On most of a layer the matching is given by one rule with one exceptional case; full rectangles need a separate argument. Everything in this section is used again for the ladders.

\subsection{Sorting by hull}

The \emph{hull} of a non-empty set $X\subseteq V$ is the interval of columns from the first to the last non-empty column of $X$. Deleting a vertex does not enlarge the hull, so we may sort $R_k$ by hull, with intervals ordered by inclusion. It then suffices to show that for every interval $I$ the group of cells with hull $I$ is matchable. After a shift of the columns, this group is the following set, where $\ell$ is the number of columns of $I$.

\begin{definition}\label{def:hullgroup}
For $\ell\ge 1$, the \emph{hull group} $\cR_k^\ell$ is the set of cells of $R_k(G_{2\times\ell})$ in which the columns $1$ and $\ell$ are non-empty.
\end{definition}

By Lemma~\ref{lem:conn}, the connected sets with hull $\{1,\dots,\ell\}$ are the words of length $\ell$ without empty column and without junction, and for $\ell\ge 2$ the only $2$-connected one is the full rectangle $U=\w F^\ell$. A connected set with $s$ single columns has $2\ell-s$ vertices. Hence:
\begin{itemize}
\item if $k\ge 2\ell-1$, the hull group contains only D-cells;
\item if $k=2\ell-2$, its B-cell is $U$, and its A-cells are the $2\ell$ sets $U\sm\{x\}$ with $x\in U$;
\item if $k\le 2\ell-3$, it has no B-cell, and its A-cells are the words without empty column and without junction that have exactly $2\ell-k-1\ge 2$ single columns.
\end{itemize}

\subsection{The rule}

\begin{lemma}[the grid rule]\label{lem:rule}
Let $k\le 2\ell-3$ and let $X$ be an A-cell of $\cR_k^\ell$. Let $i$ be the first single column of $X$, and let $(i,\rho)$ be its lone vertex. Then $i\le\ell-1$, the columns before $i$ are full, and $(i+1,\rho)\in X$. Put
\[
\pi(X)=\begin{cases}X\sm\{(\ell-1,\rho)\}=\w F^{\ell-2}\,\w .\,\rho&\text{if } X=\w F^{\ell-2}\rho\rho,\\[2pt] X\sm\{(i+1,\rho)\}&\text{otherwise.}\end{cases}
\]
Then $\pi(X)$ is a D-cell of $\cR_k^\ell$, and $\pi$ is injective.
\end{lemma}

\begin{figure}[ht]
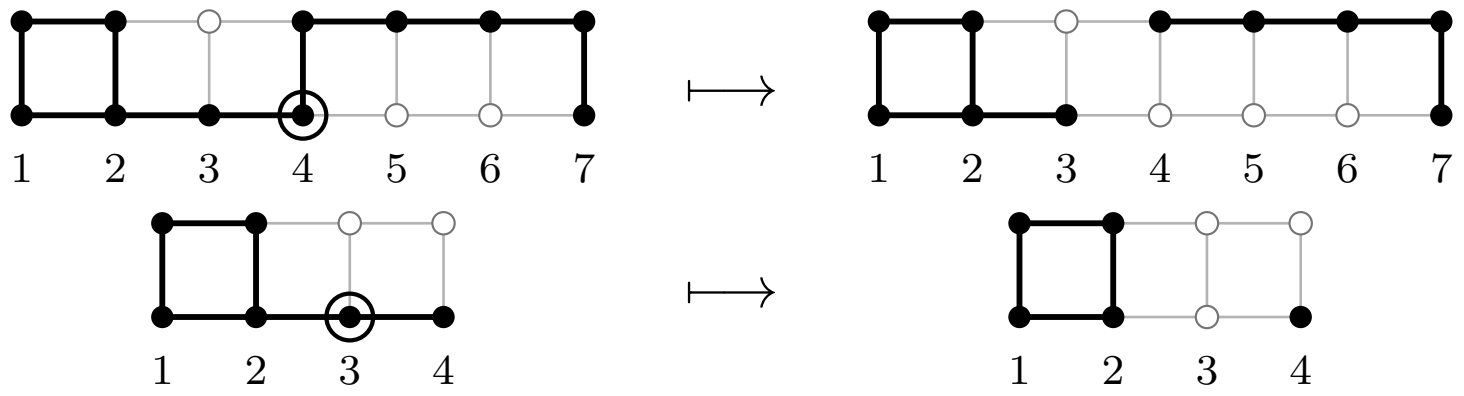

\centering
\begin{tabular}{c@{\hspace{1.2em}}c@{\hspace{1.2em}}c}
\figRuleX & $\longmapsto$ & \figRuleY\\[16pt]
\figRuleExX & $\longmapsto$ & \figRuleExY
\end{tabular}
\caption{The grid rule; the circled vertex is deleted. Top: the A-cell $\w{FF0F11F}$ of $\cR_{10}^7$ has $i=3$ and $\rho=\w 0$; deleting $(4,0)$ creates a junction in the columns $3$ and $4$. Bottom: the exceptional A-cell $\w{FF00}$ of $\cR_5^4$.}
\label{fig:rule}
\end{figure}

In words: \emph{delete the neighbour, in the next column, of the lone vertex of the first single column}. This separates everything up to that lone vertex from the rest. The rule fails only when nothing is left on the right, and then one deletes the lone vertex itself. See Figure~\ref{fig:rule}.

\begin{proof}
The cell $X$ has at least two single columns, so $i\le\ell-1$, and the columns before $i$ are full by the choice of $i$. The column $i+1$ is not empty; if it did not contain $(i+1,\rho)$, the columns $i$ and $i+1$ would form a junction. Let $L$ be the set of vertices of $X$ in the columns $1,\dots,i$. The only edge of $G[X]$ between $L$ and $X\sm L$ is the rail from $(i,\rho)$ to $v=(i+1,\rho)$. So $X\sm\{v\}$ is disconnected unless $X\sm L=\{v\}$, which happens exactly if $i+1=\ell$ and the column $\ell$ is single, that is, if $X=\w F^{\ell-2}\rho\rho$. In this exceptional case $\ell\ge 3$, because $|X|=2\ell-2=k+1\ge 4$, and deleting $(\ell-1,\rho)$ leaves a set in which the column $\ell-1$ is empty and the columns $\ell-2$ and $\ell$ are not. In the other cases the columns $1$ and $\ell$ are still non-empty in $X\sm\{v\}$, because $i+1\ge 2$, and because the column $\ell$ is full in $X$ if $i+1=\ell$. Thus in all cases $\pi(X)$ is a disconnected $k$-set in which the columns $1$ and $\ell$ are non-empty, that is, a D-cell of $\cR_k^\ell$.

To recover $X$, look at the first column of $\pi(X)$ that is not full. In the exceptional case it is empty. Otherwise it is the column $i$, it is single with lone vertex $(i,\rho)$, and $X=\pi(X)\cup\{(i+1,\rho)\}$.
\end{proof}

\begin{lemma}\label{lem:gridacyclic}
Let $k\le 2\ell-3$. The pairs $(\pi(X),X)$, where $X$ runs through the A-cells of $\cR_k^\ell$, form an acyclic matching on $\cR_k^\ell$. In particular, $\cR_k^\ell$ is matchable.
\end{lemma}

\begin{proof}
The pairs form a matching by Lemma~\ref{lem:rule}, and every A-cell is matched. No cell of $\cR_k^\ell$ is a full rectangle. For a cell $Y$ let $j(Y)$ be its first column that is not full. Deleting a vertex cannot increase $j$, and $j(\pi(X))=j(X)$ by the proof of Lemma~\ref{lem:rule}. So we may sort $\cR_k^\ell$ by $j$, and by Lemmas~\ref{lem:patchwork} and~\ref{lem:private} it suffices to show that $X$ is the only A-cell $X'$ with $\pi(X)\cov X'$ and $j(X')=j(X)$.

Let $i=j(X)$ and $X'=\pi(X)\cup\{w\}$ with $j(X')=i$. Then $w$ does not lie in the column $i$ if this column is single in $\pi(X)$. In the exceptional case the column $i=\ell-1$ is empty in $\pi(X)$; then $w$ lies in it because $X'$ is connected, and $w=(\ell-1,\rho)$ because $X'$ has no junction. Otherwise the column $i$ is single in $X'$ with lone vertex $(i,\rho)$. Since $X'$ is connected, the column $i+1$ is not empty in $X'$ and does not form a junction with the column $i$, so $(i+1,\rho)\in X'$. In both cases $X'=X$.
\end{proof}

\begin{figure}[ht]
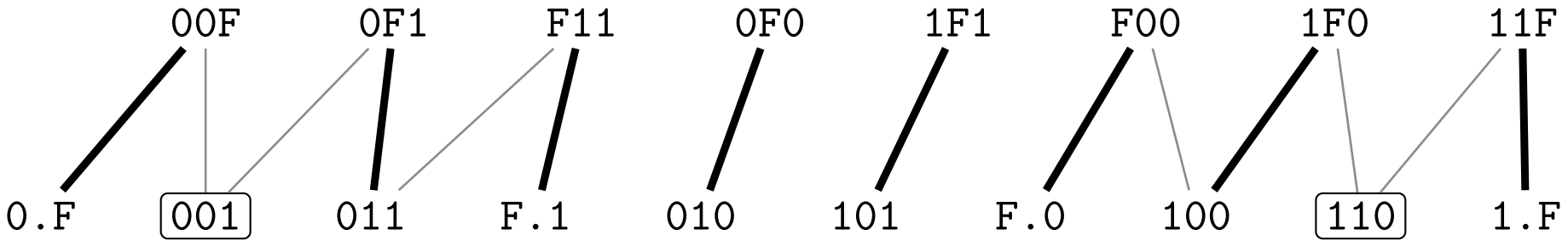

\centering
\figHasseGrid
\caption{The hull group $\cR_3^3$ of $G_{2\times 3}$: eight A-cells (top) and ten D-cells (bottom). A line joins two cells $Y\cov X$, and thick lines are the pairs of the grid rule. The cells $\w{F00}$ and $\w{F11}$ are exceptional. The two boxed D-cells are critical.}
\label{fig:hassegrid}
\end{figure}

Figure~\ref{fig:hassegrid} shows the matching on a small hull group.

\subsection{Full rectangles}\label{sec:fullrect}

Now let $k=2\ell-2$, so that $\ell\ge 3$. The hull group $\cR_k^\ell$ consists of the full rectangle $U=\w F^\ell$, the sets $U\sm\{x\}$, and the D-cells. The D-cells are the sets $U\sm\{x,y\}$ that are disconnected and in which the columns $1$ and $\ell$ are non-empty; we call such a pair $\{x,y\}$ a \emph{$2$-cut} of $U$.

\begin{lemma}\label{lem:twocuts}
The $2$-cuts of $U=\w F^\ell$ are the $2(\ell-1)$ \emph{diagonals} $\{(c,0),(c+1,1)\}$ and $\{(c,1),(c+1,0)\}$ with $1\le c\le\ell-1$, and the $\ell-2$ \emph{inner rungs} $\{(c,0),(c,1)\}$ with $2\le c\le\ell-1$. For $\ell\ge 3$, the graph $\Gamma_U$ on the vertex set $U$ whose edges are the $2$-cuts is connected.
\end{lemma}

\begin{proof}
We use Lemma~\ref{lem:conn}(a). If $x$ and $y$ lie in the same column, then $U\sm\{x,y\}$ has one empty column, and we get a $2$-cut exactly for the inner columns. If $x$ and $y$ lie in different columns, then $U\sm\{x,y\}$ has no empty column and two single columns, which form a junction if and only if they are consecutive and $x$ and $y$ lie in different rows. The diagonals form the two paths $(1,0),(2,1),(3,0),\dots$ and $(1,1),(2,0),(3,1),\dots$, which together contain all vertices, and the rung of the column $2$ joins them.
\end{proof}

\begin{figure}[ht]
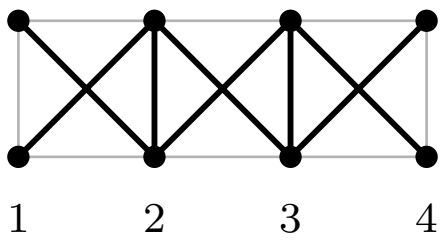

\centering
\figGamma
\caption{The graph $\Gamma_U$ for $U=\w{FFFF}$. Its edges, drawn thick, are the six diagonals and the two inner rungs. It is also the complex $\Delta_6(G_{2\times 4})$.}
\label{fig:gamma}
\end{figure}

\begin{proof}[Proof of Theorem~\textup{\ref{thm:layers}(a)}]
Sort $R_k(G_{2\times m})$ by hull; each group is a copy of a hull group $\cR_k^\ell$ with $\ell\le m$. If $k\ge 2\ell-1$, there is nothing to match. If $k\le 2\ell-3$, the hull group is matchable by Lemma~\ref{lem:gridacyclic}. If $k=2\ell-2$, the hull group is the set $\cC$ of Lemma~\ref{lem:cone} for $U$, for $W=U$ and for the graph $\Gamma_U$, which is connected by Lemma~\ref{lem:twocuts}, and Lemma~\ref{lem:cone} gives an acyclic matching whose critical elements are D-cells.
\end{proof}

For later use we record a property of the matching just constructed.

\begin{corollary}\label{cor:gridmatching}
For all $\ell\ge 1$ and $k\ge 3$, the hull group $\cR_k^\ell$ has an acyclic matching in which every A-cell and every B-cell is matched and every matched cell has at most one empty column.
\end{corollary}

\begin{proof}
In the matching of Lemma~\ref{lem:gridacyclic} the matched cells are A-cells, which have no empty column, and sets obtained from them by deleting one vertex. In the matching of Lemma~\ref{lem:cone} for $\Gamma_U$, the matched cells are $U$, the sets $U\sm\{x\}$, and sets $U\sm\{x,y\}$ for $2$-cuts $\{x,y\}$, which have at most one empty column.
\end{proof}

\subsection{Proof of Theorem~\ref{thm:grid}}

By Theorem~\ref{thm:reduction}, what remains for Theorem~\ref{thm:grid} is simple connectivity, and one case needs a separate argument.

\begin{lemma}\label{lem:pthree}
Let $m\ge 3$ and $k=2m-3$. Then $\Delta_k(G_{2\times m})$ is simply connected.
\end{lemma}

\begin{proof}
Write $\Delta=\Delta_k(G_{2\times m})$; its facets are the $3$-sets with disconnected complement. A pair $\{u,v\}$ is an edge of $\Delta$ if and only if $V\sm\{u,v\}\notin K_k$, that is, if and only if $V\sm\{u,v\}$ is not a full rectangle. So every pair of vertices is an edge of $\Delta$ except the two \emph{end rungs}, in the columns $1$ and $m$.

Let $a$ and $b$ be the two vertices of the column $2$. For every other vertex $w$, the set $\{a,b,w\}$ is a face: in its complement the column $2$ is empty and the columns $1$ and $3$ are not. These triangles form a cone $C$ with apex $a$, which contains all vertices of $\Delta$ and all edges that meet the column $2$. It suffices to show that every edge $uv$ of $\Delta$ is homotopic, relative to its end points, to an edge path in $C$; then every closed edge path can be deformed into the contractible complex $C$.

Let $uv$ be an edge that does not meet the column $2$, where $u=(c,\varepsilon)$ and the column of $v$ is at least $c$. We use induction on $c$. In each case we find a vertex $x$ such that $\{u,v,x\}$ is a face of $\Delta$ and the edges $ux$ and $xv$ either lie in $C$ or are covered by the induction hypothesis; then $uv$ is homotopic to the path $u,x,v$ across this triangle.
\begin{itemize}
\item $c=1$. Then $v\ne(1,1-\varepsilon)$, since end rungs are not edges. Let $x=(2,1-\varepsilon)$. In $V\sm\{u,v,x\}$ the vertex $(1,1-\varepsilon)$ has no neighbour, so $\{u,v,x\}$ is a face, and $ux$ and $xv$ lie in $C$.
\item $c\ge 3$. Let $x=(c-1,1-\varepsilon)$. The pair $\{x,u\}$ is a diagonal, and $V\sm\{x,u\}$ falls into a left part and a right part with no edges between them; the right part consists of $(c,1-\varepsilon)$ and the columns after $c$, and it contains $v$. If $v$ is not the only vertex of the right part, then $\{u,v,x\}$ is a face. If it is, then $v=(c,1-\varepsilon)$ and $c=m$, so $uv$ is an end rung, which is not an edge. For $c=3$ the edges $ux$ and $xv$ lie in $C$, and for $c\ge 4$ they are edges not meeting the column $2$ whose first vertex $x$ lies in the column $c-1$.\qedhere
\end{itemize}
\end{proof}

\begin{proof}[Proof of Theorem~\textup{\ref{thm:grid}}]
Let $m\ge 3$ and $3\le k\le 2m-2$, and put $p=2m-k\ge 2$; the complex $\Delta_k=\Delta_k(G_{2\times m})$ has dimension $p-1$. By Theorem~\ref{thm:layers}(a) the layers $R_3,\dots,R_{k-1}$ are matchable, so Theorem~\ref{thm:reduction} applies. It gives the homology of $\Delta_k$, and it gives $\Delta_k\simeq\bigvee_{\beta_k}S^{p-1}$ if $p=2$ or if $\Delta_k$ is simply connected. Simple connectivity holds in the remaining cases:
\begin{itemize}
\item if $p\ge 5$, by Lemma~\ref{lem:simply};
\item if $p=4$, because every $3$-set $\sigma$ is a face of $\Delta_k$: the set $V\sm\sigma$ has $k+1=2m-3$ elements, an odd number, whereas $2$-connected sets are full rectangles by Lemma~\ref{lem:conn}(b); hence $V\sm\sigma\notin K_k$, and \ref{H1} applies;
\item if $p=3$, by Lemma~\ref{lem:pthree}.
\end{itemize}
Finally, by Lemma~\ref{lem:conn}(b) the $2$-connected $(k+1)$-sets are the full rectangles with $(k+1)/2$ columns. There are $m-\frac{k+1}{2}+1$ of them if $k$ is odd, and none if $k$ is even.
\end{proof}

\begin{example}\label{ex:grid}
Let $m=4$. For $k=3$ we have $\binom 72=21$, the connected $3$-sets are the $16$ paths with three vertices, and the $2$-connected $4$-sets are the $3$ squares. So $\beta_3=21-16+3=8$ and $\Delta_3(G_{2\times 4})\simeq\bigvee_8S^4$. For $k=6$, the facets of $\Delta_6(G_{2\times 4})$ are the pairs with disconnected complement, so this complex is the graph $\Gamma_U$ of Figure~\ref{fig:gamma}. It is connected and has $8$ vertices and $8$ edges, so $\Delta_6(G_{2\times 4})\simeq S^1$, in accordance with $\beta_6=21-20+0=1$. The number $\beta_k$ can be zero: $\Delta_4(G_{2\times 3})$ is the graph $\Gamma_U$ for $U=\w{FFF}$, a tree with $6$ vertices, and $\beta_4(G_{2\times 3})=10-10+0=0$.
\end{example}

\section{Ladders: cutting the ring open}\label{sec:ring}

From now on $G=\G tn$ with $n\ge 5$, and $R_k=R_k(G)$ with $3\le k\le 2n-6$. Compared with the grid there are two new features: the columns have no first element, and a cell may go around the whole ring. In this section we handle all cells that leave enough room to be treated as in a grid, and we settle the layers with $k\le n-2$. For $k\ge n-1$ the remaining cells are described at the end of the section; they are the subject of Sections~\ref{sec:gaps}--\ref{sec:top}.

\subsection{Strip cells}

\begin{definition}\label{def:strip}
A cell of $R_k$ is a \emph{strip cell} if it has at least three empty columns, or exactly two empty columns that are consecutive. We write $\cS$ for the set of strip cells and $\cT=R_k\sm\cS$ for the set of the other cells.
\end{definition}

Deleting a vertex from a strip cell gives a set with the same property. Hence $R_k$ splits into $\cS$ and $\cT$, and $R_k$ is matchable as soon as $\cS$ and $\cT$ are.

By Lemma~\ref{lem:conn}(a), the non-empty columns of a connected set with an empty column form an arc. To a strip cell $X$ we attach a label $I(X)$, which is an arc or the symbol $\bot$:
\begin{itemize}
\item if the non-empty columns of $X$ form an arc, then $I(X)$ is this arc;
\item if they form two arcs that are separated by exactly one empty column on one side and by at least two empty columns on the other side, then $I(X)$ is the union of the two arcs and the empty column between them;
\item in all other cases $I(X)=\bot$.
\end{itemize}
An arc that occurs as a label has at most $n-2$ columns, and the cells with label $\bot$ are D-cells.

\begin{lemma}\label{lem:striphull}
If $Y\cov X$ are strip cells, then $I(Y)=I(X)\ne\bot$.
\end{lemma}

\begin{proof}
By Lemma~\ref{lem:layerfaces}, $X$ is an A-cell or a B-cell, so it is connected and $I(X)$ is the arc of its non-empty columns. If $X$ is a B-cell, it is a full rectangle by Lemma~\ref{lem:conn}(b), and $Y$ has the same non-empty columns. Let $X$ be an A-cell and $Y=X\sm\{v\}$, where $v$ is a cut vertex of $X$. If $v$ lies in a full column, the non-empty columns do not change. Let $v$ be the lone vertex of a column $c$. If $c$ were the first or the last column of $I(X)$, then $v$ would have at most one neighbour in $X$ and would not be a cut vertex. So $c$ is an inner column of $I(X)$, and the non-empty columns of $Y$ form two arcs, separated by $c$ on one side and by at least two empty columns on the other. Hence $I(Y)=I(X)$.
\end{proof}

\begin{proposition}\label{prop:strips}
The set $\cS$ of strip cells is matchable.
\end{proposition}

\begin{proof}
By Lemma~\ref{lem:striphull} we may sort $\cS$ by the label $I$, where different labels are incomparable; the group with label $\bot$ consists of D-cells. Fix an arc $I$ with $\ell\le n-2$ columns. The cells with label $I$ are subsets of $V(I)$ in which the first and the last column of $I$ are non-empty. Reading along $I$ (Lemma~\ref{lem:arc}) maps this group injectively into the hull group $\cR_k^\ell$, and it preserves the types of cells and the relation $\cov$, because $G[V(I)]$ is a grid.

The image contains all A-cells and B-cells of $\cR_k^\ell$. Indeed, such a cell is connected, so the corresponding subset of $V(I)$ has the $n-\ell\ge 2$ columns outside $I$ as its empty columns, and these form an arc; so it is a strip cell with label $I$. The image also contains every D-cell of $\cR_k^\ell$ with at most one empty column, by the definition of the label. By Corollary~\ref{cor:gridmatching}, $\cR_k^\ell$ has an acyclic matching in which all A-cells and B-cells are matched and all matched cells lie in the image. Its pairs form an acyclic matching on the group with label $I$ in which all A-cells and B-cells are matched.
\end{proof}

\subsection{The layers with \texorpdfstring{$k\le n-2$}{k <= n-2}}

\begin{proposition}\label{prop:smallk}
If $3\le k\le n-3$, then every cell of $R_k$ is a strip cell. Hence $R_k$ is matchable.
\end{proposition}

\begin{proof}
A D-cell has $k\le n-3$ vertices, so at least three columns are empty. An A-cell is connected and has $k+1\le n-2$ vertices; by Lemma~\ref{lem:conn}(a) its empty columns form an arc, which has at least two columns. A B-cell has $k+2\le n-1$ vertices, so it is a full rectangle by Lemma~\ref{lem:conn}(b), and it has $n-\frac{k+2}{2}\ge\frac{n+1}{2}\ge 3$ empty columns.
\end{proof}

For $k=n-2$ a new kind of cell appears. We need a simple fact about cyclic orders, which is used again in Section~\ref{sec:top}.

\begin{lemma}\label{lem:nonneighbour}
Let $\Omega\subseteq\Zn$ with $|\Omega|\ge 4$, and let $\Gamma_\Omega$ be the graph on $\Omega$ in which two elements are adjacent if and only if they are not consecutive in $\Zn$. Then $\Gamma_\Omega$ is connected.
\end{lemma}

\begin{proof}
It suffices to connect two elements $a$ and $a+1$ of $\Omega$. If some $c\in\Omega\sm\{a,a+1\}$ is different from $a-1$ and $a+2$, then $a,c,a+1$ is a path in $\Gamma_\Omega$. Otherwise $\Omega=\{a-1,a,a+1,a+2\}$, and $a+1,\,a-1,\,a+2,\,a$ is a path, because the differences $2$, $3$ and $2$ between its consecutive elements are not $\pm 1$ in $\Zn$ for $n\ge 5$.
\end{proof}

\begin{proposition}\label{prop:kn2}
If $k=n-2$, then $\cT$ is matchable.
\end{proposition}

\begin{proof}
We first determine the cells of $\cT$; recall that they have at most two empty columns, and that two empty columns are not consecutive.

A D-cell of $\cT$ has $n-2$ vertices and at least $n-2$ non-empty columns. Hence it has exactly two empty columns, which are not consecutive, and all other columns are single.

An A-cell of $\cT$ is connected and has $n-1$ vertices, so some column is empty. Its empty columns form an arc, so there is exactly one empty column $z$, and all other columns are single. By Lemma~\ref{lem:conn}(a) there is no junction, so the lone vertices form a path through the columns $z+1,\dots,z-1$. We call such a cell a \emph{rail path}.

A B-cell of $\cT$ has $n$ vertices. If it had an empty column, it would be a full rectangle with $n/2$ columns by Lemma~\ref{lem:conn}(b), so it would have $n/2\ge 3$ empty columns and would be a strip cell. So all its columns are single. Two consecutive single columns are joined by an edge unless they form a junction; so a connected set of this kind has at most one junction, and if it has one, it is a path. Thus a B-cell of $\cT$ is a cycle that passes once through every column.

\emph{Circular ladders.} Let $t=0$. A set with one vertex in each column and without junction is one of the two \emph{rails} $Q_\varepsilon=\{(i,\varepsilon):i\in\Zn\}$, and both rails are B-cells. The rail paths are the sets $Q_\varepsilon\sm\{x\}$. By Lemma~\ref{lem:layerfaces}, the cells $Y\cov Q_\varepsilon\sm\{x\}$ are the sets $Q_\varepsilon\sm\{x,y\}$ where $y$ is an inner vertex of the path $Q_\varepsilon\sm\{x\}$, that is, where the columns of $x$ and $y$ are different and not consecutive. So for each $\varepsilon$, the cells of $\cT$ contained in $Q_\varepsilon$ form the set $\cC$ of Lemma~\ref{lem:cone} for $U=W=Q_\varepsilon$ and for the graph $\Gamma_{\Zn}$ of Lemma~\ref{lem:nonneighbour}, where we identify a vertex with its column. This graph is connected, so Lemma~\ref{lem:cone} gives an acyclic matching on each of the two sets, and every A-cell and every B-cell of $\cT$ is matched. The two sets are disjoint, and each contains all lower covers of its elements; so $\cT$ splits into these two sets and a set of D-cells.

\emph{M\"obius ladders.} Let $t=1$. The rails and the seam edges form a single cycle of length $2n$,
\[
(0,0),\ (1,0),\ \dots,\ (n-1,0),\ (0,1),\ (1,1),\ \dots,\ (n-1,1),
\]
which we call the \emph{rail cycle}. A set with one vertex in each column and without junction among the columns $0,\dots,n-1$ lies in one row, and then the columns $n-1$ and $0$ form a junction; so there are no B-cells in $\cT$. The lone vertices of a rail path form a path whose edges are rails and seam edges, so the rail paths are the sets of $n-1$ vertices that follow each other on the rail cycle. We match the rail path $X=\{v_1,v_2,\dots,v_{n-1}\}$, with its vertices listed in the order of the rail cycle, with
\[
Y=X\sm\{v_2\}.
\]
Since $v_2$ is an inner vertex of the path, $Y$ is a D-cell. If the column of $v_1$ is $c$, the empty columns of $Y$ are $c-1$ and $c+1$, which are not consecutive; so $Y\in\cT$. A rail path that contains $Y$ contains $v_1$ and $v_{n-1}$. On the rail cycle these two vertices are joined by one path with $n-1$ vertices and one with $n+3$ vertices, so $X$ is the only rail path that contains them. Hence every matched D-cell has exactly one upper cover in $\cT$, the pairs $(Y,X)$ form a matching in which every A-cell is matched, and this matching is acyclic by Lemma~\ref{lem:private}.
\end{proof}

\begin{corollary}\label{cor:small}
For $3\le k\le n-2$ the layer $R_k$ is matchable.
\end{corollary}

\begin{proof}
For $k\le n-3$ this is Proposition~\ref{prop:smallk}. For $k=n-2$ the layer splits into $\cS$ and $\cT$, which are matchable by Propositions~\ref{prop:strips} and~\ref{prop:kn2}.
\end{proof}

\subsection{The dense range}\label{sec:kinds}

\begin{figure}[ht]
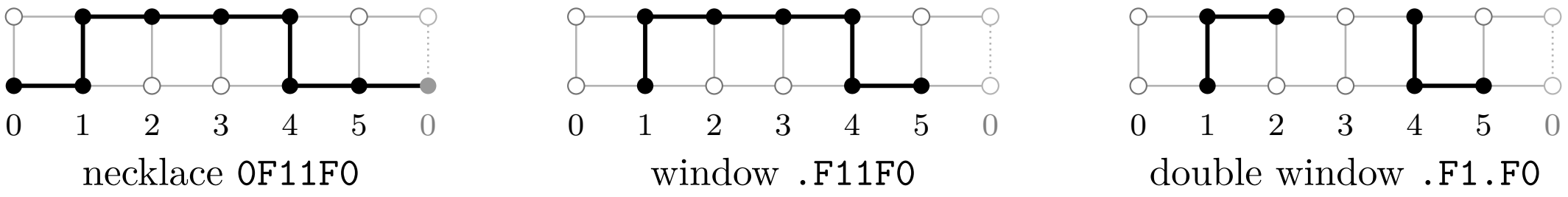

\centering
\begin{tabular}{c@{\hspace{2.4em}}c@{\hspace{2.4em}}c}
\figNeck & \figWind & \figDouble\\[3pt]
\small necklace $\w{0F11F0}$ & \small window $\w{.F11F0}$ & \small double window $\w{.F1.F0}$
\end{tabular}
\caption{Three cells of $\cT$ for $CL_6$ and $k=6$: a B-cell, an A-cell and a D-cell. Each is obtained from the previous one by deleting a lone vertex.}
\label{fig:kinds}
\end{figure}

It remains to show that $\cT$ is matchable when
\[
n-1\le k\le 2n-6 .
\]
We call this the \emph{dense range}; it is not empty because $n\ge 5$. We put
\[
j=k+1-n,\qquad h=2n-3-k,
\]
so that $j\ge 0$, $h\ge 3$ and $j+h=n-2$. The cells of $\cT$ have at most two empty columns, and we name them accordingly (Figure~\ref{fig:kinds}):
\begin{itemize}
\item a \emph{necklace} has no empty column;
\item a \emph{window} has exactly one empty column $z$; we write $W(z)$ for the set of windows in $\cT$ with empty column $z$, and we read a window in $W(z)$ along the arc $[z+1,z-1]$;
\item a \emph{double window} has exactly two empty columns, and these are not consecutive.
\end{itemize}

\begin{lemma}\label{lem:kinds}
Let $k$ be in the dense range.
\begin{enumerate}
\item Every double window is a D-cell, and no window is a B-cell. A window is an A-cell if it has no junction, and a D-cell otherwise.
\item Let $Y\cov X$ be cells of $\cT$. If $X$ is a necklace, then $Y$ is a necklace or a window. If $X\in W(z)$, then $Y\in W(z)$ or $Y$ is a double window.
\end{enumerate}
\end{lemma}

\begin{proof}
(a) The non-empty columns of a double window do not form an arc, so it is disconnected. A $2$-connected window would be a full rectangle with $n-1$ columns by Lemma~\ref{lem:conn}(b), with $2n-2>k+2$ vertices. The last statement is Lemma~\ref{lem:conn}(a).

(b) Deleting a vertex creates at most one new empty column.
\end{proof}

The numbers of full and single columns of a cell of $\cT$ are determined by its kind and its type.

\begin{lemma}\label{lem:sizes}
Let $X\in\cT$ have $f$ full and $s$ single columns. Then $(f,s)$ is given by the following table.
\begin{center}\upshape
\begin{tabular}{lccc}
\toprule
& D-cell & A-cell & B-cell\\\midrule
necklace & $(j-1,\,h+3)$ & $(j,\,h+2)$ & $(j+1,\,h+1)$\\
window & $(j,\,h+1)$ & $(j+1,\,h)$ & none\\
double window & $(j+1,\,h-1)$ & none & none\\\bottomrule
\end{tabular}
\end{center}
\end{lemma}

\begin{proof}
A set with $e$ empty columns has $f+s=n-e$ and $2f+s$ vertices, so it has $n-e+f$ vertices. For a necklace that is a B-cell this gives $n+f=k+2$, hence $f=j+1$ and $s=n-f=h+1$. The other entries are obtained in the same way, and the entries ``none'' are Lemma~\ref{lem:kinds}(a).
\end{proof}

\section{Gaps and the statistic \texorpdfstring{$P$}{P}}\label{sec:gaps}

In this section $k$ is in the dense range, and we study the necklaces, windows and double windows of $\cT$. We define a number $P(X)$ for every cell $X\in\cT$ that does not decrease when a vertex is deleted and is bounded above. This divides $\cT$ into a \emph{low part} and a \emph{top part}, which are treated in Sections~\ref{sec:low} and~\ref{sec:top}.

\subsection{Like and unlike vertices}

Let $A$ be an arc. By Lemma~\ref{lem:arc} the graph $\langle A\rangle$ is a grid; in particular it is connected and bipartite.

\begin{definition}\label{def:like}
Two vertices $u,u'\in V(A)$ are \emph{unlike along $A$} if their distance in $\langle A\rangle$ is odd, and \emph{like along $A$} if it is even.
\end{definition}

So ``like along $A$'' is an equivalence relation on $V(A)$ whose two classes are the two sides of the bipartition of $\langle A\rangle$. Adjacent vertices are unlike; in particular the two vertices of a column are unlike. If $A'$ is an arc contained in $A$, then two vertices of $V(A')$ are like along $A'$ if and only if they are like along $A$. The colours of Section~\ref{sec:graphs} decide which vertices are like.

\begin{lemma}\label{lem:likecolour}
Let $A$ be an arc and $u,u'\in V(A)$.
\begin{enumerate}
\item If $A$ does not pass the seam, or if $u$ and $u'$ lie on the same side of the seam, then $u$ and $u'$ are unlike along $A$ if and only if they have different colours.
\item If $A$ passes the seam and $u$ and $u'$ lie on different sides of it, then $u$ and $u'$ are unlike along $A$ if and only if the sum of their colours is congruent to $1+\mu$ modulo $2$.
\end{enumerate}
\end{lemma}

\begin{proof}
For $v\in V(A)$ let $\chi(v)$ be the colour of $v$ if $v$ lies before the seam or $A$ does not pass the seam, and the colour of $v$ plus $\mu$, modulo $2$, if $v$ lies after the seam. The edges of $\langle A\rangle$ are rungs, rails and, if $A$ passes the seam, the two seam edges. By Lemma~\ref{lem:colours}, $\chi$ takes different values at the two ends of each of these edges. Since $\langle A\rangle$ is connected, two vertices are unlike along $A$ if and only if their values of $\chi$ differ.
\end{proof}

\subsection{Gaps}

\begin{definition}\label{def:gaps}
Let $X\subseteq V$. A \emph{gap} of $X$ is an arc $[i,i']$ with $i\ne i'$ such that the columns $i$ and $i'$ are single in $X$ and all other columns of the arc are full in $X$. We write it as $(i,i')$ and say that it \emph{begins} at $i$ and \emph{ends} at $i'$. Its \emph{size} is the number of its full columns. The gap is \emph{perfect} if the lone vertices of the columns $i$ and $i'$ are unlike along $[i,i']$, and it is a \emph{defect} if they are like. A defect of size $1$ is a \emph{pendant gap}.
\end{definition}

\begin{figure}[ht]
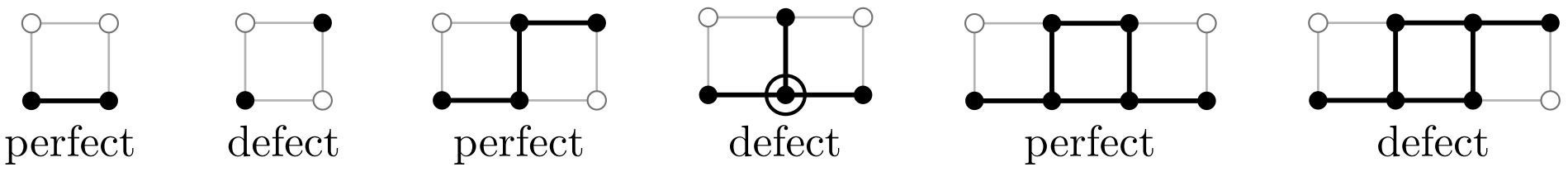

\centering
\begin{tabular}{c@{\hspace{1.9em}}c@{\hspace{1.9em}}c@{\hspace{1.9em}}c@{\hspace{1.9em}}c@{\hspace{1.9em}}c}
\figGa & \figGb & \figGc & \figGd & \figGe & \figGf\\[3pt]
\small perfect & \small defect & \small perfect & \small defect & \small perfect & \small defect
\end{tabular}
\caption{Gaps of sizes $0$, $1$ and $2$, read along their arcs. A gap is perfect if its two lone vertices are at odd distance. The defect of size $0$ is a junction. The defect of size $1$ is a pendant gap, and its pivot is circled.}
\label{fig:gaps}
\end{figure}

A necklace with $s\ge 2$ single columns has $s$ gaps, one from each single column to the next. In a window or a double window, two single columns that follow each other bound a gap unless an empty column lies between them. Figure~\ref{fig:gaps} shows the gaps of size at most $2$.

\begin{lemma}\label{lem:gapcalc}
Let $X\subseteq V$.
\begin{enumerate}
\item A gap of size $0$ is a defect if and only if its two columns form a junction.
\item Let $(i,i')$ be a gap of size $1$ with full column $c$. If the gap is a defect, then exactly one vertex of the column $c$ is adjacent to both lone vertices; we call it the \emph{pivot} of the pendant gap. If the gap is perfect, then each vertex of the column $c$ is adjacent to exactly one of the two lone vertices.
\item \emph{Splitting.} Let $(i,i')$ be a gap of $X$, let $c$ be one of its full columns and $v$ a vertex of the column $c$. In $X\sm\{v\}$ the gap $(i,i')$ is replaced by the two gaps $(i,c)$ and $(c,i')$, and all other gaps stay the same. If $(i,i')$ is perfect, exactly one of the two new gaps is perfect. If $(i,i')$ is a defect, the two new gaps are both perfect for one choice of $v$ in the column $c$, and both defects for the other choice.
\item \emph{Parity.} If $X$ is a necklace with at least two single columns, then the number of perfect gaps of $X$ is congruent to $\mu$ modulo $2$.
\end{enumerate}
\end{lemma}

\begin{proof}
Let $u$ and $u'$ be the lone vertices of the columns $i$ and $i'$.

(a) Along an arc with two columns, two vertices in different columns are at distance $1$ or $2$.

(b) Read along $[i,i']$, the vertices $u$ and $u'$ lie in the columns $1$ and $3$ of a grid with three columns. They are like if and only if they lie in the same row. In this case the vertex of the column $2$ in that row is adjacent to both, and the other vertex of the column $2$ to neither. If they lie in different rows, each vertex of the column $2$ is adjacent to exactly one of them.

(c) The first statement is clear. Let $w$ be the vertex of the column $c$ other than $v$; it is the lone vertex of this column in $X\sm\{v\}$. Since $[i,c]$ and $[c,i']$ are contained in $[i,i']$, we may decide along $[i,i']$ which of $u$, $w$ and $u'$ are like. If $u$ and $u'$ are unlike, then $w$ is like exactly one of them. If $u$ and $u'$ are like, then $w$ is like both or unlike both, and both cases occur because the two vertices of the column $c$ are unlike.

(d) Let $i_1<\dots<i_s$ be the single columns, and let $c_q\in\{0,1\}$ be the colour of the lone vertex of the column $i_q$. For $q<s$ the gap $(i_q,i_{q+1})$ does not pass the seam, so by Lemma~\ref{lem:likecolour}(a) it is perfect if and only if $c_q+c_{q+1}$ is odd. The gap $(i_s,i_1)$ passes the seam, so by Lemma~\ref{lem:likecolour}(b) it is perfect if and only if $c_s+c_1+\mu$ is odd. Hence the number of perfect gaps is congruent to $\sum_{q<s}(c_q+c_{q+1})+c_s+c_1+\mu\equiv\mu$ modulo $2$.
\end{proof}

We often use part~(c) backwards. If a single column $c$ ends a gap $(i,c)$ and begins a gap $(c,i')$ with $i\ne i'$, then adding the missing vertex of the column $c$ \emph{merges} the two gaps into the gap $(i,i')$, which is perfect if and only if exactly one of the two gaps was perfect.

Part~(d) is the only place in Sections~\ref{sec:gaps}--\ref{sec:top} where the two families of ladders behave differently, and they do so only through $\mu$.

\subsection{Connectivity of necklaces}

Lemma~\ref{lem:conn} does not apply to necklaces. Their connectivity is decided by the two smallest kinds of defects.

\begin{lemma}\label{lem:neckconn}
Let $X$ be a necklace with at least three single columns, with $J$ junctions and $S$ pendant gaps.
\begin{enumerate}
\item $X$ is connected if and only if $J\le 1$.
\item If $J=1$, then $X$ has a cut vertex.
\item If $J=0$, the cut vertices of $X$ are exactly the pivots of its pendant gaps.
\end{enumerate}
Consequently $\kappa(X)=0$ if $J\ge 2$; $\kappa(X)=1$ if $J=1$, or if $J=0$ and $S\ge 1$; and $\kappa(X)=2$ if $J=S=0$.
\end{lemma}

\begin{proof}
(a) As in the proof of Lemma~\ref{lem:conn}(a), every column of $X$ is connected, and two consecutive columns are joined by an edge of $G[X]$ unless they form a junction; edges of $G$ only join vertices of the same or of consecutive columns. So if $J\ge 2$, the junctions cut the ring of columns into pieces without edges between them, and if $J\le 1$, then $X$ is connected.

(b) Let $c$ be a single column that does not belong to the junction, and let $v$ be its lone vertex. In $X\sm\{v\}$ the column $c$ is empty and the junction is still there, so $X\sm\{v\}$ is disconnected by Lemma~\ref{lem:conn}(a).

(c) Let $v\in X$. If $v$ is the lone vertex of a column $c$, then $X\sm\{v\}$ has the empty column $c$ and no junction, so it is connected by Lemma~\ref{lem:conn}(a). Let $v$ lie in a full column $c$, and let $w$ be the other vertex of this column. Then $X\sm\{v\}$ is a necklace whose junctions are among the pairs of columns $(c-1,c)$ and $(c,c+1)$. By (a), $v$ is a cut vertex of $X$ if and only if both pairs are junctions of $X\sm\{v\}$, that is, if and only if the columns $c-1$ and $c+1$ are single in $X$ and neither of their lone vertices is adjacent to $w$. A vertex in a column next to $c$ is adjacent to exactly one of $v$ and $w$. So the condition says that $(c-1,c+1)$ is a gap of $X$ whose two lone vertices are both adjacent to $v$, which by part~(b) of Lemma~\ref{lem:gapcalc} means that it is a pendant gap with pivot $v$.
\end{proof}

\subsection{The statistic \texorpdfstring{$P$}{P}}

\begin{definition}\label{def:P}
For $X\subseteq V$ let
\[
P(X)=\#\{\text{perfect gaps of } X\}+2\cdot\#\{\text{empty columns of } X\}.
\]
\end{definition}

\begin{example}\label{ex:P}
Let $G=CL_6$ and $k=6$, so that $j=1$, $h=3$ and $\mu=0$. Since $\mu=0$, a gap is perfect if and only if its two lone vertices have different colours (Lemma~\ref{lem:likecolour}). In the necklace $\w{0F11F0}$ of Figure~\ref{fig:kinds} the lone vertices $(0,0)$, $(2,1)$, $(3,1)$, $(5,0)$ have the colours $0,1,0,1$, so its four gaps are perfect and $P=4$. The window $\w{.F11F0}$ has two perfect gaps and one empty column, and the double window $\w{.F1.F0}$ has no gap and two empty columns; again $P=4$. For $G=M_{12}$ the same word $\w{0F11F0}$ describes a necklace with only three perfect gaps: the gap $(5,0)$ passes the seam and is a junction. This agrees with Lemma~\ref{lem:gapcalc}(d), since now $\mu=1$.
\end{example}

Deleting the lone vertex of a single column $c$ is called \emph{plucking} the column $c$.

\begin{lemma}\label{lem:Pmono}
Let $X\in\cT$ and $v\in X$ with $Y=X\sm\{v\}\in\cT$. Then $P(Y)\ge P(X)$. More precisely:
\begin{enumerate}
\item if $v$ lies in a full column of a perfect gap, then $P(Y)=P(X)$;
\item if $v$ lies in a full column of a defect, then $P(Y)=P(X)+2$ or $P(Y)=P(X)$, according to whether the defect is split into two perfect gaps or into two defects;
\item if $v$ lies in a full column that belongs to no gap, then every gap of $X$ is a gap of $Y$;
\item if $v$ is the lone vertex of a column $c$, then $P(Y)=P(X)+2-p$, where $p\in\{0,1,2\}$ is the number of perfect gaps of $X$ that begin or end at $c$.
\end{enumerate}
\end{lemma}

\begin{proof}
Parts (a) and (b) follow from Lemma~\ref{lem:gapcalc}(c), and (c) is clear. In (d) the column $c$ is empty in $Y$; the gaps of $Y$ are the gaps of $X$ that neither begin nor end at $c$, and the number of empty columns grows by one.
\end{proof}

\begin{lemma}\label{lem:Pmax}
The cells of $\cT$ have the following numbers of gaps, and at least the following defects.
\begin{center}\upshape
\begin{tabular}{llll}
\toprule
kind & type & number of gaps & defects\\\midrule
necklace & B & $h+1$ & \\
necklace & A & $h+2$ & at least one junction or pendant gap\\
necklace & D & $h+3$ & at least two junctions\\
window & A & $h-1$ & \\
window & D & $h$ & at least one junction\\
double window & D & $h-3$ or $h-2$ & \\\bottomrule
\end{tabular}
\end{center}
A double window has $h-3$ gaps if each of its two arcs of non-empty columns contains a single column, and $h-2$ gaps otherwise. Consequently $P(X)\le h+1$ for every necklace and every window $X\in\cT$, and $P(X)\le h+2$ for every double window.
\end{lemma}

\begin{proof}
A necklace with $s$ single columns has $s$ gaps. In a window all single columns lie in one arc of non-empty columns, so there are $s-1$ gaps. A double window has two such arcs, and an arc with $s'\ge 1$ single columns contains $s'-1$ gaps. With the values of $s$ from Lemma~\ref{lem:sizes} this gives the numbers of gaps. The defects are forced by Lemma~\ref{lem:neckconn} for necklaces and by Lemma~\ref{lem:kinds}(a) for windows. The bounds follow by adding $2$ for each empty column.
\end{proof}

\begin{definition}\label{def:toplow}
The \emph{top part} of $\cT$ is $\Ttop=\{X\in\cT:\ P(X)\ge h+1\}$, and the \emph{low part} is $\Tlow=\cT\sm\Ttop$.
\end{definition}

\begin{corollary}\label{cor:topclosed}
The set $\cT$ splits into $\Ttop$ and $\Tlow$. Hence $R_k$ is matchable as soon as $\cS$, $\Ttop$ and $\Tlow$ are.
\end{corollary}

\begin{proof}
If $X\in\Ttop$ and $Y\cov X$ in $\cT$, then $P(Y)\ge P(X)\ge h+1$ by Lemma~\ref{lem:Pmono}. The second statement holds because $R_k$ splits into $\cS$ and $\cT$.
\end{proof}

The reason for this division is the following. In a cell of the low part some gap is a defect that is not forced by the type of the cell, and such a defect leaves enough freedom to imitate the grid rule. In the top part every gap that can be perfect is perfect. These cells are rigid, but there are few of them, and they can be listed.

\section{The low part}\label{sec:low}

We keep the notation of Section~\ref{sec:gaps}; in particular $k$ is in the dense range. In this section we prove that the low part $\Tlow=\{X\in\cT:P(X)\le h\}$ is matchable (Theorem~\ref{thm:low}). There are three rules: one for windows, which is a variant of the grid rule, and two for necklaces, according to whether $P\ge 1$ or $P=0$. Each rule leaves a few A-cells or B-cells unmatched, and in each case these turn out to have $P=h+1$, so they belong to the top part.

We first sort $\Tlow$ by the number of empty columns, the cells with more empty columns coming first; this is allowed because deleting a vertex never makes an empty column non-empty. The cells with two empty columns are double windows, which are D-cells. By Lemma~\ref{lem:kinds}(b), the windows can be sorted further by their empty column $z$. It therefore suffices to show that $W(z)\cap\Tlow$ is matchable for every $z$ (Corollary~\ref{cor:lowwindows}) and that the set of necklaces in $\Tlow$ is matchable (Sections~\ref{sec:frames}--\ref{sec:pzero}).

\subsection{Windows: the run rule}\label{sec:run}

Fix a column $z$. A window in $W(z)$ is read along the arc $[z+1,z-1]$, which has $n-1$ columns; we number them $1,\dots,n-1$ in their order along the arc. By Lemmas~\ref{lem:kinds}(a) and~\ref{lem:sizes}, a window is an A-cell if it has no junction and a D-cell otherwise, and it has at least $h\ge 3$ single columns.

\begin{definition}\label{def:run}
Let $Y\in W(z)$. The \emph{run} of $Y$ is the longest sequence of consecutive columns that begins with the first single column of $Y$, consists of single columns, and contains no junction. We write $i(Y)$ for the first single column and $a(Y)$ for the number of columns of the run.

Let $X\in W(z)$ be an A-cell whose run does not contain the last column $n-1$ of the arc. Let $u$ be the lone vertex of the last column of the run, and let $w$ be the neighbour of $u$ in the next column. We put $\varphi(X)=X\sm\{w\}$.
\end{definition}

So the run rule is the grid rule of Lemma~\ref{lem:rule}, except that it looks at the end of the first run of single columns instead of at the first single column.

\begin{lemma}\label{lem:runrule}
\begin{enumerate}
\item Let $X\in W(z)$ be an A-cell for which $\varphi(X)$ is defined. Then $w\in X$, and $\varphi(X)$ is a D-cell in $W(z)$ with $i(\varphi(X))=i(X)$ and $a(\varphi(X))=a(X)$.
\item The pairs $(\varphi(X),X)$ form an acyclic matching on $W(z)$.
\item The A-cells $X\in W(z)$ for which $\varphi(X)$ is not defined are the two windows whose words along the arc are $\w F^{j+1}\rho^h$, $\rho\in\{\w 0,\w 1\}$. They satisfy $P(X)=h+1$.
\end{enumerate}
\end{lemma}

\begin{proof}
(a) Let $c$ be the column after the run. It is not empty. If it were single, it would not form a junction with the last column of the run, because $X$ has no junction, and the run would be longer. So $c$ is full and $w\in X$. In $\varphi(X)$ the column $c$ is single, and its lone vertex is not adjacent to $u$. Hence $\varphi(X)$ has a junction and no new empty column, and it is a D-cell in $W(z)$. Its first single column is that of $X$, and its run is that of $X$, since the new junction stops it.

(b) Let $Y\cov X$ in $W(z)$. Then $X$ is an A-cell, and $Y=X\sm\{v\}$ for a vertex $v$ of a full column $d$ of $X$. If $d$ comes before $i(X)$, then $i(Y)=d<i(X)$. Otherwise $i(Y)=i(X)$, and the run of $X$ is still a sequence of single columns without junction in $Y$, so $a(Y)\ge a(X)$. Hence we may sort $W(z)$ by the pair $(i,-a)$ in lexicographic order, and partners lie in the same group by (a). By Lemmas~\ref{lem:patchwork} and~\ref{lem:private} it remains to show the following: if $X$ and $X'$ are A-cells with $\varphi(X)\cov X'$ and $(i(X'),a(X'))=(i(X),a(X))$, then $X'=X$. This also shows that $\varphi$ is injective.

Let $c'$ be the last column of the run of $X$ and $c$ the column after it. These two columns form a junction of $\varphi(X)$, and $X'=\varphi(X)\cup\{w'\}$ has no junction, so $w'$ lies in $c'$ or in $c$. If $w'$ lay in $c'$, this column would be full in $X'$; then either $c'=i(X)$ and $i(X')>i(X)$, or the run of $X'$ would end before $c'$ and $a(X')<a(X)$. So $w'$ lies in $c$, and $X'=X$.

(c) The rule is not defined if and only if all columns from $i(X)$ on are single. Since there is no junction, this means that the word of $X$ is $\w F^{f}\rho^{s}$, where $f=j+1$ and $s=h$ by Lemma~\ref{lem:sizes}. The $h-1$ gaps of such a window have size $0$ and are not junctions, so they are perfect, and $P(X)=(h-1)+2$.
\end{proof}

A matched pair must not cross the border between the low part and the top part. The following lemma guarantees this.

\begin{lemma}\label{lem:noescape}
Let $Y\cov X$ in $W(z)$ with $Y\in\Ttop$. Then all gaps of $X$ are perfect, and $X\in\Ttop$.
\end{lemma}

\begin{proof}
By Lemma~\ref{lem:Pmax}, the D-cell $Y$ has $h$ gaps, one of which is a junction, and $P(Y)\ge h+1$ means that all other gaps are perfect. We have $X=Y\cup\{x\}$ for a vertex $x$ of a single column $c$ of $Y$, and $c$ belongs to the junction, because $X$ has no junction. If $c$ also begins or ends a second gap of $Y$, adding $x$ merges this perfect gap and the junction into one perfect gap (Lemma~\ref{lem:gapcalc}(c)). Otherwise the junction disappears. In both cases all gaps of $X$ are perfect, and since $X$ has $h-1$ gaps, $P(X)=h+1$.
\end{proof}

\begin{corollary}\label{cor:lowwindows}
For every column $z$, the set $W(z)\cap\Tlow$ is matchable.
\end{corollary}

\begin{proof}
Let $X$ be an A-cell in $W(z)\cap\Tlow$. Then $\varphi(X)$ is defined by Lemma~\ref{lem:runrule}(c), and $\varphi(X)\in\Tlow$ by Lemma~\ref{lem:noescape}. Hence the pairs $(\varphi(X),X)$ with $X\in\Tlow$ form a matching on $W(z)\cap\Tlow$ in which every A-cell is matched. It is acyclic, because it is part of the acyclic matching of Lemma~\ref{lem:runrule}(b).
\end{proof}

\subsection{Necklaces with \texorpdfstring{$P\ge 1$}{P >= 1}: frames}\label{sec:frames}

For a necklace $X$, let $\Phi(X)$ be the set of full columns of $X$ that lie in perfect gaps.

\begin{lemma}\label{lem:PPhi}
Let $Y\cov X$ be necklaces in $\cT$. Then exactly one of the following holds:
\begin{enumerate}[label=\textup{(\roman*)}]
\item $P(Y)=P(X)+2$;
\item $P(Y)=P(X)$ and $\Phi(Y)\subsetneq\Phi(X)$;
\item $P(Y)=P(X)$, $\Phi(Y)=\Phi(X)$, and $Y$ is obtained from $X$ by splitting a defect into two defects.
\end{enumerate}
\end{lemma}

\begin{proof}
We have $Y=X\sm\{v\}$ for a vertex $v$ of a full column $c$, which lies in some gap of $X$. If this gap is perfect, it is split into a perfect gap and a defect by Lemma~\ref{lem:gapcalc}(c); then $P$ does not change and $\Phi(Y)\subseteq\Phi(X)\sm\{c\}$. If it is a defect, it is split into two perfect gaps, which gives (i), or into two defects, which gives (iii).
\end{proof}

By Lemma~\ref{lem:PPhi}, the necklaces in $\Tlow$ can be sorted by the pair $(P,\Phi)$, where $(P',\Phi')\le(P,\Phi)$ means that $P'>P$, or that $P'=P$ and $\Phi'\subseteq\Phi$. Inside a group the only relations $Y\cov X$ are those of type~(iii), in which a defect is split into two defects. We now describe the groups with $P\ge 1$.

\begin{definition}\label{def:frame}
Let $X$ be a necklace with $P(X)\ge 1$. A single column of $X$ is \emph{anchored} if it begins or ends a perfect gap. The \emph{frame} $F(X)$ of $X$ is obtained from $X$ by adding the missing vertex in every single column that is not anchored. A \emph{frame} is a necklace with $P\ge 1$ all of whose single columns are anchored.
\end{definition}

\begin{lemma}\label{lem:frames}
Let $X$ be a necklace with $P(X)\ge 1$.
\begin{enumerate}
\item The set $F(X)$ is a frame. Its single columns are the anchored columns of $X$, and it has the same perfect gaps as $X$.
\item If $Y\cov X$ is a necklace with $P(Y)=P(X)$ and $\Phi(Y)=\Phi(X)$, then $F(Y)=F(X)$.
\end{enumerate}
\end{lemma}

\begin{proof}
(a) A perfect gap begins and ends at different columns, so $X$ has at least two anchored columns. Let $c$ be a single column that is not anchored. It ends a defect $(c^-,c)$ and begins a defect $(c,c^+)$, and $c^-\ne c^+$ because besides $c$ there are at least two anchored columns. By Lemma~\ref{lem:gapcalc}(c), adding the missing vertex of $c$ merges the two defects into the defect $(c^-,c^+)$ and changes no other gap. So the perfect gaps and the anchored columns stay the same, and the other single columns that are not anchored stay so. Repeating this for all single columns that are not anchored gives the claim.

(b) By Lemma~\ref{lem:PPhi}, $Y$ is obtained by splitting a defect of $X$ into two defects at some column $c$. Then $c$ is a single column of $Y$ that is not anchored, and the other single columns are anchored in $Y$ if and only if they are anchored in $X$.
\end{proof}

By Lemma~\ref{lem:frames}, the necklaces of $\cT$ with a given frame $F$ all have the same pair $(P,\Phi)$ as $F$. We call the set of these necklaces the \emph{frame class} of $F$. Each group of the sorting by $(P,\Phi)$ with $P\ge 1$ is a disjoint union of frame classes, and by Lemma~\ref{lem:frames}(b) there is no relation $Y\cov X$ between different frame classes of a group. Hence it suffices to show that every frame class with $P\le h$ is matchable.

\subsection{The interval model}\label{sec:interval}

A frame class has a simple combinatorial model: one only has to record which full columns inside the defects of the frame have been made single.

\begin{definition}\label{def:interval}
Let $\lambda=(\lambda_1,\dots,\lambda_d)$ be integers $\lambda_i\ge 0$, and let each index $i$ be marked \emph{closed} or \emph{open}. We think of $i$ as an interval with the \emph{positions} $1,\dots,\lambda_i$. A \emph{choice} is a tuple $T=(T_1,\dots,T_d)$ of sets $T_i\subseteq\{1,\dots,\lambda_i\}$. We put $|T|=\sum_i|T_i|$, and we write $T\cup\{y\}$ and $T\sm\{y\}$ for adding and removing a position $y$. The \emph{pairs} of $T$ in the interval $i$ are the pairs of consecutive elements of $\{0\}\cup T_i\cup\{\lambda_i+1\}$ if $i$ is closed, and of $\{0\}\cup T_i$ if $i$ is open. The \emph{difference} of a pair is its larger element minus its smaller one. Let $J(T)$ and $S(T)$ be the numbers of pairs of $T$, in all intervals together, with difference $1$ and $2$; we call them \emph{junction pairs} and \emph{pendant pairs}. For an integer $\tau$, the \emph{interval model} $\cI(\lambda;\tau)$ is the set of choices $T$ of the following three types:
\begin{center}
\begin{tabular}{ll}
\toprule
B-cell & $|T|=\tau$ and $J(T)=S(T)=0$\\
A-cell & $|T|=\tau+1$, and $J(T)=1$ or $J(T)=0<S(T)$\\
D-cell & $|T|=\tau+2$ and $J(T)\ge 2$\\\bottomrule
\end{tabular}
\end{center}
The relation on $\cI(\lambda;\tau)$ is $T'\cov T$ if $T'=T\cup\{y\}$ for a position $y\notin T$.
\end{definition}

Larger choices thus lie lower; they will correspond to smaller vertex sets. Open intervals are needed only in Section~\ref{sec:pzero}.

\begin{lemma}\label{lem:frameclass}
Let $F$ be a frame with $f(F)$ full columns, and let $\gamma_1,\dots,\gamma_d$ be its defects. Let $\lambda_i$ be the size of $\gamma_i$, number the full columns of $\gamma_i$ as the positions $1,\dots,\lambda_i$ along its arc, and regard $\gamma_i$ as a closed interval. Put $\tau=f(F)-j-1$. For a necklace $X$ with frame $F$, let $T(X)$ be the choice of the positions that are single in $X$. Then $X\mapsto T(X)$ is a bijection from the frame class of $F$ onto $\cI(\lambda;\tau)$ that preserves the types of cells and the relation $\cov$.
\end{lemma}

\begin{proof}
A necklace with frame $F$ is obtained from $F$ by deleting one vertex in each column of some set of full columns, in such a way that the perfect gaps of $F$ survive and all new gaps are defects. So these columns lie in the defects of $F$. Conversely, let $T$ be any choice. In each defect $\gamma_i$ we make the positions of $T_i$ single, keeping in each such column the vertex that is like the lone vertices at the two ends of $\gamma_i$; these two lone vertices are like each other, since $\gamma_i$ is a defect. Then all new gaps are defects, and this is the only way to achieve that: if some column of $T_i$ kept the other vertex, the gap ending at the first such column would be perfect. Hence there is exactly one necklace $X_T$ with frame $F$ and $T(X_T)=T$. Its gaps are the perfect gaps of $F$ and one defect for each pair of $T$, whose size is the difference of the pair minus $1$. By Lemma~\ref{lem:gapcalc}(a), $X_T$ has $J(T)$ junctions and $S(T)$ pendant gaps.

The necklace $X_T$ has $f(F)-|T|$ full columns. By Lemma~\ref{lem:sizes}, it can be a cell of $R_k$ only if $|T|\in\{\tau,\tau+1,\tau+2\}$. In these cases it has at least $h+1\ge 4$ single columns, and by Lemma~\ref{lem:neckconn} it is a B-cell, an A-cell or a D-cell exactly under the conditions of Definition~\ref{def:interval}. Finally, $X_{T'}$ is obtained from $X_T$ by deleting one vertex if and only if $T'$ is obtained from $T$ by adding one position.
\end{proof}

The next lemma is the main tool of this section. It is stated for a subset $\cU$ of an interval model, because it is applied twice: to a whole interval model in Corollary~\ref{cor:lownecklaces}, and to a proper subset in Section~\ref{sec:pzero}. On a first reading one may take $\cU=\cI(\lambda;\tau)$; then conditions (U1) and (U2) hold trivially.

\begin{lemma}[interval lemma]\label{lem:interval}
Let $\cI=\cI(\lambda;\tau)$ be an interval model with $\lambda_1\ge 1$, and let $x$ be the position $1$ of the first interval. Let $\cU\subseteq\cI$ have the following two properties.
\begin{enumerate}[label=\textup{(U\arabic*)}]
\item If $T\in\cU$ and $T'\cov T$ in $\cI$, then $T'\in\cU$.
\item If $T\in\cU$ is an A-cell with $x\in T$ and $T\sm\{x\}\in\cI$, then $T\sm\{x\}\in\cU$.
\end{enumerate}
Then there is an acyclic matching on $\cU$ in which every A-cell and every B-cell is matched.
\end{lemma}

\begin{proof}
The matching is defined in two steps.
\begin{description}[leftmargin=1.5em]
\item[Step 1] Match $T\cup\{x\}$ with $T$ whenever $x\notin T$ and both choices lie in $\cU$.
\item[Step 2] Match every A-cell $T\in\cU$ that is not matched in Step~1 with $T\cup\{y\}$, where $y$ is the middle element of the first pendant pair of $T$ that does not contain $x$.
\end{description}
Here ``first'' refers to the order of the intervals and, inside an interval, to the order of the positions. In (1)--(5) we show that this is a matching on $\cU$ in which all A-cells and B-cells are matched, and in (6) that it is acyclic.

(1) \emph{Adding $x$.} Let $T\in\cI$ with $x\notin T$, and let $a$ be the element that follows $0$ in the first interval, if there is one; then $a\ge 2$. Adding $x$ creates the junction pair $\{0,x\}$ and replaces the pair $\{0,a\}$ by $\{x,a\}$. Hence
\begin{equation}\label{eq:addx}
J(T\cup\{x\})=J(T)+1+[a=2],
\end{equation}
where $[a=2]$ is $1$ if $a$ exists and equals $2$, and $0$ otherwise.

(2) \emph{B-cells.} Let $T\in\cU$ be a B-cell. Since $J(T)=S(T)=0$, we have $x\notin T$ and $a\ne 2$. By~\eqref{eq:addx}, $T\cup\{x\}$ is an A-cell of $\cI$, and it lies in $\cU$ by (U1). So $T$ is matched in Step~1.

(3) \emph{A-cells without $x$.} Let $T\in\cU$ be an A-cell with $x\notin T$. By~\eqref{eq:addx}, $T\cup\{x\}$ is a D-cell if and only if $J(T)=1$ or $a=2$; in this case it lies in $\cU$ by (U1), and $T$ is matched in Step~1. Otherwise $J(T)=0$ and $a\ne 2$, the choice $T\cup\{x\}$ is not in $\cI$, and $T$ has a pendant pair because it is an A-cell. We say that $T$ is \emph{of type R1}.

(4) \emph{A-cells with $x$.} Let $T\in\cU$ be an A-cell with $x\in T$. Then $\{0,x\}$ is the only junction pair of $T$. Removing $x$ deletes this pair and, if $x$ has a successor $a'$, replaces $\{x,a'\}$ by $\{0,a'\}$, where $a'\ge 3$. So $T\sm\{x\}$ has no junction pair, and its pendant pairs are the pendant pairs of $T$ that do not contain $x$. If there is no such pair, then $T\sm\{x\}$ is a B-cell of $\cI$, it lies in $\cU$ by (U2), and $T$ is matched with it in Step~1. If there is such a pair, then $T\sm\{x\}\notin\cI$, and $T$ is not matched in Step~1. We say that $T$ is \emph{of type R2}.

(5) \emph{Step 2 is well defined and injective.} Let $T$ be of type R1 or R2, let $\{u,u+2\}$ be its first pendant pair that does not contain $x$, and let $y=u+1$ and $D=T\cup\{y\}$. Adding $y$ replaces the pendant pair by the two junction pairs $\{u,y\}$ and $\{y,u+2\}$ and changes no other pair. Hence $J(D)\ge 2$, $D$ is a D-cell of $\cI$, and $D\in\cU$ by (U1). Also $y\ne x$: for type R2 because $x\in T$, and for type R1 because $y=x$ would mean $u=0$ and $a=2$.

The cell $D$ is not matched in Step~1. For type R1 this holds because $x\notin D$. For type R2, the choice $D\sm\{x\}$ still has the two junction pairs through $y$, which do not contain $x$, so it is not an A-cell and does not lie in $\cI$.

The cell $D$ determines $T$. Indeed, $x\in D$ if and only if $T$ is of type R2. For type R1, $T$ has no junction pair, so $y$ is the only element of $D$ that lies in two junction pairs. For type R2, the junction pairs of $D$ are $\{0,x\}$ and the two pairs through $y$. The element $x$ lies in only one of them, because $u\ne x$ and the successor of $x$ in $D$ is still $a'\ge 3$. So again $y$ is the only element of $D$ that lies in two junction pairs, and $T=D\sm\{y\}$.

(6) \emph{Acyclicity.} The pairs of Step~1 with a B-cell have the form $(B\cup\{x\},B)$. After such a pair a gradient path goes down to an A-cell $B\cup\{y\}$ with $y\ne x$. This A-cell does not contain $x$, so it is not the lower partner of a B-cell, and A-cells are lower partners of nothing else; so the path stops there. If a pair with a B-cell followed another pair $(Y',X')$ in a gradient path, then $X'$ would cover an A-cell, so $X'$ would be a B-cell, and the path would have stopped after $(Y',X')$. Hence a closed gradient path consists of pairs $(D,A)$ of D-cells and A-cells. These are of three types: \emph{S1} if $D=A\cup\{x\}$, and \emph{R1} and \emph{R2} according to the type of $A$ in Step~2. Suppose that the pair $(D_0,A_0)$ is followed by the pair $(D_1,A_1)$; thus $D_1=A_0\cup\{y\}$ for some position $y$, and $D_1\ne D_0$.
\begin{itemize}
\item If $(D_0,A_0)$ is of type S1, then $x\notin A_0$ and $y\ne x$, so $x\notin D_1$. Pairs of the types S1 and R2 have $x\in D$. So $(D_1,A_1)$ is of type R1.
\item If $(D_0,A_0)$ is of type R1, then $A_0\cup\{x\}\notin\cI$ by (3), so again $x\notin D_1$, and $(D_1,A_1)$ is of type R1. Since $A_0$ has no junction pair, every junction pair of $D_1$ contains $y$. By (5), the two junction pairs of $D_1$ have only one element in common, namely the element that was added to $A_1$. So this element is $y$, and $A_1=A_0$, which is impossible because $A_0$ has only one partner.
\item If $(D_0,A_0)$ is of type R2, then $x\in D_1$, so $(D_1,A_1)$ is of type S1 or R2. Suppose that it is of type R2. The only junction pair of $A_0$ is $\{0,x\}$, so all other junction pairs of $D_1$ contain $y$. By (5), $D_1$ has two junction pairs other than $\{0,x\}$, and their only common element is the one that was added to $A_1$. Hence this element is $y$, and $A_1=A_0$, which is impossible.
\end{itemize}
Thus along a gradient path the types of the pairs occur in the order R2, S1, R1, each at most once, and no gradient path is closed.
\end{proof}

\begin{figure}[ht]
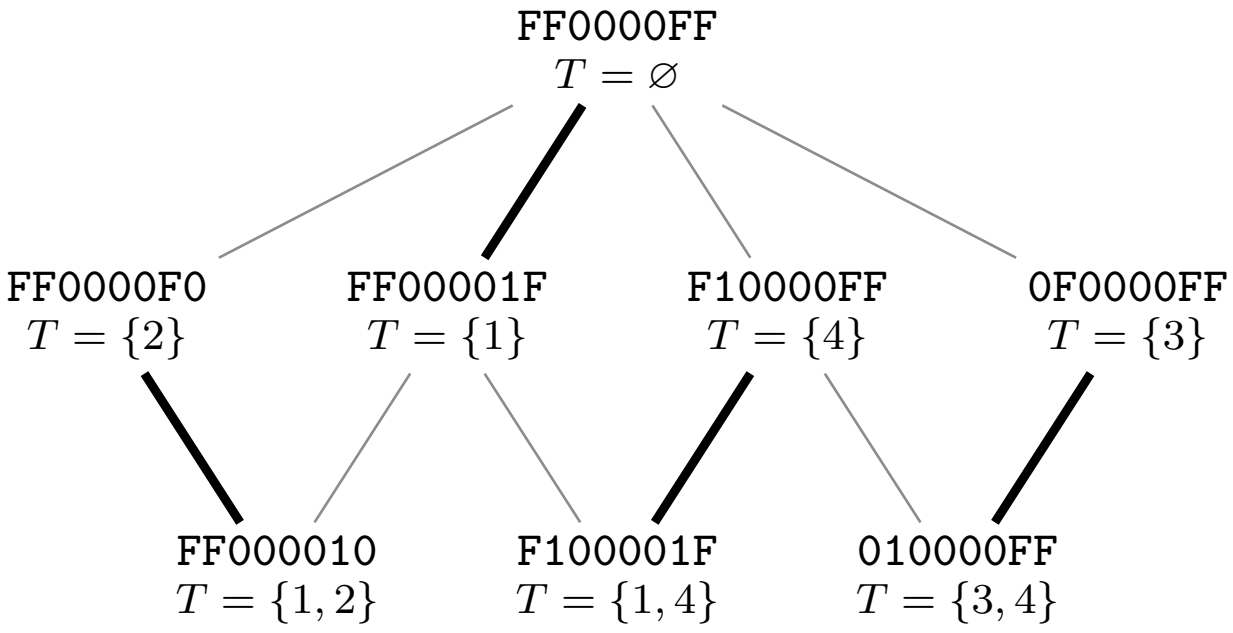

\centering
\figHasseFrame
\caption{The frame class of the frame $F=\w{FF0000FF}$ in $M_{16}$ for $k=10$, where $j=h=3$. The only defect of $F$ is the gap $(5,2)$, whose full columns $6,7,0,1$ are the positions $1,2,3,4$. Thus the class is a copy of $\cI((4);0)$, and each cell is labelled with its choice $T$. Thick lines are the pairs of the matching. The B-cell $F$ is matched in Step~1 with $T=\{1\}$, the pairs for $T=\{2\}$ and $T=\{4\}$ are also from Step~1, and $T=\{3\}$ is of type R1.}
\label{fig:hasseframe}
\end{figure}

Figure~\ref{fig:hasseframe} shows the matching of Lemma~\ref{lem:interval} on a small frame class.

\begin{corollary}\label{cor:lownecklaces}
Every frame class of necklaces in $\Tlow$ is matchable.
\end{corollary}

\begin{proof}
By Lemma~\ref{lem:frameclass}, the frame class of a frame $F$ is a copy of an interval model $\cI(\lambda;\tau)$ with $d$ closed intervals. If some $\lambda_i\ge 1$, we may assume that $i=1$, and Lemma~\ref{lem:interval} with $\cU=\cI(\lambda;\tau)$ applies. Suppose that all $\lambda_i=0$. Then the only choice is the empty one. It has $d$ junction pairs and no pendant pair, so it is a B-cell only if $(d,\tau)=(0,0)$ and an A-cell only if $(d,\tau)=(1,-1)$. In the first case $F$ is a B-cell without defect, and in the second case $F$ is an A-cell whose only defect is a junction. By Lemma~\ref{lem:Pmax}, $P(F)=h+1$ in both cases, so $F\notin\Tlow$.
\end{proof}

\subsection{Necklaces with \texorpdfstring{$P=0$}{P = 0}: the cyclic model}\label{sec:pzero}

A necklace with $P=0$ has no anchored column, so it has no frame. Such necklaces exist only on bipartite ladders, and they are described by their sets of single columns.

\begin{definition}\label{def:cyclic}
Let $\sigma\ge 2$. For a set $T\subseteq\Zn$ with at least two elements, the \emph{pairs} of $T$ are the pairs $(u,u')$ of elements of $T$ that follow each other in the cyclic order of $\Zn$, and the \emph{difference} of such a pair is the number of steps from $u$ to $u'$. As before, $J(T)$ and $S(T)$ are the numbers of pairs with difference $1$ and $2$. The \emph{cyclic model} $\cZ(n;\sigma)$ is the set of all $T\subseteq\Zn$ of the three types of Definition~\ref{def:interval}, with $\tau$ replaced by $\sigma$. Again $T'\cov T$ means that $T'$ is obtained from $T$ by adding one element.
\end{definition}

\begin{lemma}\label{lem:Pzero}
Suppose that $\cT$ contains a necklace with $P=0$. Then $\mu=0$, and a necklace has $P=0$ if and only if all its lone vertices have the same colour. For each of the two colours, sending a necklace to its set of single columns is a bijection, preserving the types of cells and the relation $\cov$, from the set of necklaces in $\cT$ whose lone vertices all have this colour onto $\cZ(n;h+1)$. There is no relation $Y\cov X$ between necklaces of different colours.
\end{lemma}

\begin{proof}
We have $\mu=0$ by Lemma~\ref{lem:gapcalc}(d). Then by Lemma~\ref{lem:likecolour} the two lone vertices of a gap are like if and only if they have the same colour, so all gaps of a necklace are defects if and only if all its lone vertices have the same colour.

Fix a colour. For every $T\subseteq\Zn$ with at least two elements there is exactly one necklace $X_T$ whose single columns are the elements of $T$ and whose lone vertices have the given colour. Its gaps are defects, one for each pair of $T$, of size one less than the difference of the pair. As in the proof of Lemma~\ref{lem:frameclass}, Lemmas~\ref{lem:sizes}, \ref{lem:gapcalc}(a) and~\ref{lem:neckconn} show that $X_T$ is a B-cell, an A-cell or a D-cell of $R_k$ exactly if $T$ is one in $\cZ(n;h+1)$. Moreover, $X_{T'}$ is obtained from $X_T$ by deleting one vertex if and only if $T'$ is obtained from $T$ by adding one element. Finally, if $Y\cov X$ are necklaces, then the lone vertices of $X$ are lone vertices of $Y$, so the colours agree.
\end{proof}

\begin{lemma}[cyclic lemma]\label{lem:cyclic}
For $\sigma\ge 4$ there is an acyclic matching on $\cZ(n;\sigma)$ in which every A-cell and every B-cell is matched.
\end{lemma}

\begin{proof}
We identify $\Zn$ with $\{0,\dots,n-1\}$. A \emph{double gap} of $T$ is an element $q$ such that $q\notin T$ and $q+1\notin T$. Let $p(T)$ be the smallest double gap of $T$, and $p(T)=n$ if there is none. If $p(T)<n$, let $a(T)$ be the first element of $T$ after $p(T)+1$ in the cyclic order, and let $o(T)$ be the number of elements of $\Zn$ strictly between $p(T)+1$ and $a(T)$; if $p(T)=n$, put $o(T)=0$.

Let $T'=T\cup\{w\}$. Adding an element creates no double gap. If $w\in\{p(T),p(T)+1\}$, then $p(T')>p(T)$. If $w$ lies strictly between $p(T)+1$ and $a(T)$, then $p(T')=p(T)$ and $o(T')<o(T)$. In all other cases $p$ and $a$ do not change. Hence we may sort $\cZ(n;\sigma)$ by the pair $(p,o)$, where $(p',o')\le(p,o)$ means that $p'>p$, or that $p'=p$ and $o'\le o$. We show that every group is matchable.

\emph{The group with $p=n$.} Here every pair has difference $1$ or $2$, so the group contains no B-cell. Let $T$ be an A-cell of the group. It has $\sigma+1\ge 5$ pairs, at most one of which is a junction pair, and at most two pendant pairs share an element with that junction pair. Hence $T$ has a pendant pair that is disjoint from its junction pair, or any pendant pair if $T$ has no junction pair. Let $(u,u+2)$ be the first such pair in some fixed order, and match $T$ with $D=T\cup\{u+1\}$. Then $D$ has no double gap and at least two junction pairs, so it is a D-cell of the group. We claim that $T$ is the only upper cover of $D$ in the group. Indeed, removing an element $w$ from $D$ creates no double gap only if both pairs of $D$ at $w$ are junction pairs. The junction pairs of $D$ are the two pairs at $u+1$ and possibly the junction pair of $T$, which is disjoint from $\{u,u+2\}$; so $w=u+1$. By the claim, the pairs $(D,T)$ form a matching, and it is acyclic by Lemma~\ref{lem:private}.

\emph{A group with $p<n$.} Fix $p<n$ and $a$, and let $\cG$ be the group of all $T$ with $p(T)=p$ and $a(T)=a$. Every $T\in\cG$ contains $a$ and none of the elements $p,p+1,\dots,a-1$. Let $\lambda$ be the number of elements strictly between $a$ and $p$ in the cyclic order $a,a+1,\dots,p$, and regard these elements as the positions $1,\dots,\lambda$ of one open interval; so the position $q$ is the element $a+q$, and $a$ plays the role of $0$. The pair of $T$ that ends at $a$ has difference at least $3$, and the other pairs of $T$ are the pairs of the set $T^\circ$ of positions in $T$. Therefore $T\mapsto T^\circ$ identifies $\cG$ with a subset $\cU$ of the interval model $\cI((\lambda);\sigma-1)$, preserving types and the relation $\cov$. If $\cG$ is not empty, then $\lambda\ge\sigma-1\ge 1$. We verify the two conditions of Lemma~\ref{lem:interval}, where $x=a+1$.

(U1) Adding a position to $T\in\cG$ changes neither $p$ nor $a$.

(U2) Let $T\in\cG$ be an A-cell with $x\in T$ such that $T'=T\sm\{x\}$ lies in the interval model. Since $T'$ has one element less than the A-cell $T$, it is a B-cell, so it has neither a junction pair nor a pendant pair. The set $T'$ still has the double gap $p$, and $a$ is still its first element after $p+1$. So if $T'\notin\cG$, then $T'$ has a double gap $q<p$ that is not a double gap of $T$. Suppose that this is the case. Then $q\in\{x-1,x\}$, and since $x-1=a\in T'$, we get $q=x$ and $x+1\notin T$. So $x<p$, and none of the elements $x,x+1,\dots,p-1$ is a double gap of $T$. If $x+1=p$, then $T=\{a,x\}$. Otherwise $x+1$ is not a double gap of $T$, so $x+2\in T$, and $x+2<p$. Then $x+3\notin T$, because $T'$ has no junction pair. If $x+3=p$, then $T=\{a,x,x+2\}$. Otherwise $x+3$ is not a double gap of $T$, so $x+4\in T$, and $(x+2,x+4)$ is a pendant pair of $T'$, which is impossible. In all cases $T$ has at most three elements. But an A-cell has $\sigma+1\ge 5$ elements. This contradiction shows that $T'\in\cG$.

By Lemma~\ref{lem:interval}, $\cU$ has an acyclic matching in which every A-cell and every B-cell is matched, and so has $\cG$.
\end{proof}

\subsection{Conclusion}

\begin{theorem}\label{thm:low}
For every $k$ in the dense range, the low part $\Tlow$ is matchable.
\end{theorem}

\begin{proof}
We sort $\Tlow$ by the number of empty columns. The double windows are D-cells. The windows are sorted by their empty column, and each set $W(z)\cap\Tlow$ is matchable by Corollary~\ref{cor:lowwindows}. The necklaces are sorted by $(P,\Phi)$. A group with $P\ge 1$ is a disjoint union of frame classes without relations between them, and these are matchable by Corollary~\ref{cor:lownecklaces}. The group with $P=0$ is empty if $\mu=1$. If $\mu=0$, it consists of two copies of $\cZ(n;h+1)$ without relations between them (Lemma~\ref{lem:Pzero}), and these are matchable by Lemma~\ref{lem:cyclic}, because $h+1\ge 4$.
\end{proof}

\section{The top part}\label{sec:top}

We keep the notation of Sections~\ref{sec:gaps} and~\ref{sec:low}: $k$ is in the dense range, $j=k+1-n$ and $h=2n-3-k\ge 3$. In this section we prove that the top part $\Ttop=\{X\in\cT:P(X)\ge h+1\}$ is matchable (Theorem~\ref{thm:top}). This completes the proof of Theorem~\ref{thm:layers}, and Theorem~\ref{thm:ladders} follows at the end of the section.

The cells of the top part are rigid: almost all of their gaps are perfect, so a cell is nearly determined by its full columns. We first list the cells, then remove one family of pairs that does not fit into the general pattern, and then sort the rest by the set of full columns. The last step depends on whether $k\equiv\mu$ or $k\not\equiv\mu$ modulo $2$. All congruences in this section are modulo $2$.

\subsection{The cells of the top part}

\begin{lemma}\label{lem:census}
The cells of $\Ttop$ are exactly the cells of $\cT$ listed in the following table. Here $f$ is the number of full columns, all gaps that are not mentioned are perfect, and the last column gives an example for $CL_6$ and $k=6$.
\begin{center}\small\upshape
\begin{tabular}{@{}llcll@{}}
\toprule
kind & type & $f$ & description & example\\\midrule
perfect necklace & B & $j+1$ & no defect & \w{0F11F0}\\
junction necklace & A & $j$ & one defect, a junction & \w{0F1100}\\
pendant necklace & A & $j$ & one defect, a pendant gap & \w{1F1111}\\
crossed necklace & D & $j-1$ & two junctions with a common column & \w{101111}\\
necklace & D & $j-1$ & two junctions without a common column & \w{100111}\\
perfect window & A & $j+1$ & no defect & \w{.F11F0}\\
window & D & $j$ & one defect, a junction & \w{.F1100}\\
double window & D & $j+1$ & any double window with $P\ge h+1$ & \w{.F1.F0}\\\bottomrule
\end{tabular}
\end{center}
All necklaces and windows in $\Ttop$ have $P=h+1$. Necklaces occur in $\Ttop$ only if $k\equiv\mu$.
\end{lemma}

\begin{proof}
We go through the rows of the table in Lemma~\ref{lem:Pmax}; the values of $f$ are those of Lemma~\ref{lem:sizes}. A necklace that is a B-cell has $h+1$ gaps, so $P\ge h+1$ means that all of them are perfect. A necklace that is an A-cell has $h+2$ gaps and at least one defect, so $P\ge h+1$ means that there is exactly one defect; by Lemma~\ref{lem:neckconn} it is a junction if the necklace has a junction, and a pendant gap otherwise. A necklace that is a D-cell has $h+3$ gaps and at least two junctions, so $P\ge h+1$ means that the defects are exactly two junctions. A window that is an A-cell has $h-1$ gaps, which must all be perfect. A window that is a D-cell has $h$ gaps, among them a junction, and all other gaps must be perfect. In all these cases $P=h+1$. For a necklace, $P\equiv\mu$ by Lemma~\ref{lem:gapcalc}(d), and $h+1\equiv k$.

Conversely, the sets described in the table are cells of the stated types by Lemmas~\ref{lem:neckconn} and~\ref{lem:kinds}(a).
\end{proof}

\subsection{Pendant necklaces}

A pendant necklace has only one lower cover, and this cover has fewer full columns. We pair these cells off first.

\begin{lemma}\label{lem:pendant}
\begin{enumerate}
\item Let $X$ be a pendant necklace in $\Ttop$, and let $v$ be the pivot of its pendant gap. Then $X\sm\{v\}$ is a crossed necklace in $\Ttop$, and it is the only lower cover of $X$ in $R_k$.
\item Every crossed necklace in $\Ttop$ is equal to $X\sm\{v\}$ for exactly one pendant necklace $X$ in $\Ttop$ with pivot $v$.
\item Let $\Pi$ be the set of pairs $(X\sm\{v\},X)$ from (a), and let $\cT'$ be the set of cells of $\Ttop$ that are neither pendant nor crossed necklaces. If $M$ is an acyclic matching on $\cT'$, then $M\cup\Pi$ is an acyclic matching on $\Ttop$.
\end{enumerate}
\end{lemma}

\begin{proof}
(a) Since $X$ has no junction, its only cut vertex is $v$ by Lemma~\ref{lem:neckconn}(c). By Lemma~\ref{lem:layerfaces}(b), $Y=X\sm\{v\}$ is the only lower cover of $X$, and it is a D-cell. Let $c$ be the column of $v$. By Lemma~\ref{lem:gapcalc}(b), the other vertex of this column is adjacent to neither of the lone vertices of the columns $c-1$ and $c+1$. Hence the pendant gap of $X$ is split into the two junctions $(c-1,c)$ and $(c,c+1)$ of $Y$, and $P(Y)=P(X)$ by Lemma~\ref{lem:Pmono}(b).

(b) Let $Y$ be a crossed necklace with the junctions $(c-1,c)$ and $(c,c+1)$, and let $v$ be the vertex of the column $c$ that is not in $Y$. In $X=Y\cup\{v\}$ the two junctions are merged into the gap $(c-1,c+1)$, which is a defect of size $1$, and the other gaps are perfect as in $Y$. So $X$ is a pendant necklace in $\Ttop$. Its pivot lies in the column $c$, and it is not the lone vertex of this column in $Y$, which is adjacent to neither of its neighbours in the gap; so the pivot is $v$. If $X'$ is any pendant necklace with pivot $v'$ and $X'\sm\{v'\}=Y$, then by (a) the column of $v'$ lies in two junctions of $Y$, so it is the column $c$, and $X'=X$.

(c) By (a) and (b), $\Pi$ is a matching on the set of pendant and crossed necklaces, so $M\cup\Pi$ is a matching on $\Ttop$. In a closed gradient path $Y_0,X_0,Y_1,X_1,\dots$ every $X_i$ has the two different lower covers $Y_i$ and $Y_{i+1}$. Hence no $X_i$ is a pendant necklace, no pair $(Y_i,X_i)$ lies in $\Pi$, and the path is a closed gradient path of $M$.
\end{proof}

\subsection{Sorting by the full columns}

For $X\subseteq V$ let $\Lambda(X)$ be the set of its full columns. Deleting a vertex does not create a full column, so we may sort $\cT'$ by $\Lambda$, with sets of columns ordered by inclusion. In a group all cells have the same number of full columns, and by Lemma~\ref{lem:census} this number is $j-1$, $j$ or $j+1$. A relation $Y\cov X$ inside a group means that $Y$ is obtained from $X$ by plucking a single column. We treat the three kinds of groups in turn.

\smallskip\noindent\emph{Groups with $j-1$ full columns.} Such a group consists of necklaces with two junctions without a common column. These are D-cells, and there is nothing to do.

\begin{lemma}\label{lem:groupj}
Let $\cG$ be a group of $\cT'$ whose cells have $j$ full columns. For a junction necklace $X\in\cG$ let $\eta(X)$ be the set obtained by plucking the first single column of $X$ that does not belong to the junction. Then $\eta(X)\in\cG$, and the pairs $(\eta(X),X)$ form an acyclic matching on $\cG$ in which every A-cell is matched.
\end{lemma}

\begin{proof}
By Lemma~\ref{lem:census}, the cells of $\cG$ are junction necklaces and windows whose only defect is a junction. A junction necklace $X$ has $h+2\ge 5$ single columns, and every single column outside the junction begins and ends a perfect gap. Let $c$ be such a column and $Y$ the set obtained by plucking it. Then $Y$ is a window with a junction, hence a D-cell by Lemma~\ref{lem:kinds}(a), and $P(Y)=P(X)$ by Lemma~\ref{lem:Pmono}(d). So $Y$ is a window in $\cG$ whose only defect is a junction.

An upper cover of $Y$ in $\cG$ has the same full columns as $Y$, so it is obtained by adding one of the two vertices of the column $c$. One of them gives $X$. The other gives a necklace $X'$ in which the column $c$ has the other lone vertex. Since the two vertices of a column are unlike, the two gaps of $X'$ at the column $c$ are defects, and so is the junction. Thus $P(X')<h+1$ and $X'\notin\Ttop$. Thus $X$ is the only upper cover of $Y$ in $\cG$. In particular $\eta$ is injective, the pairs $(\eta(X),X)$ form a matching, and this matching is acyclic by Lemma~\ref{lem:private}.
\end{proof}

\subsection{Groups with \texorpdfstring{$j+1$}{j+1} full columns}

From now on we fix a set $\Lambda\subseteq\Zn$ of $j+1$ columns, we write $\cG_\Lambda$ for the group of the cells of $\cT'$ with $\Lambda(X)=\Lambda$, and we put
\[
\Omega=\Zn\sm\Lambda,\qquad |\Omega|=n-j-1=h+1\ge 4 .
\]
In a cell of $\cG_\Lambda$ every column of $\Omega$ is single or empty, and by Lemma~\ref{lem:census} the cells of $\cG_\Lambda$ are perfect necklaces, perfect windows and double windows.

\begin{lemma}\label{lem:contents}
\begin{enumerate}
\item For every $z\in\Omega$, the group $\cG_\Lambda$ contains exactly two perfect windows with empty column $z$. Each is obtained from the other by exchanging the lone vertex of every single column for the other vertex of that column.
\item If $k\equiv\mu$, the group $\cG_\Lambda$ contains exactly two perfect necklaces $B^0$ and $B^1$, and every perfect window in $\cG_\Lambda$ is obtained from exactly one of them by plucking a column. If $k\not\equiv\mu$, the group contains no necklace.
\item Let $X\in\cG_\Lambda$ be a perfect window with empty column $z$. Its lower covers in $\cG_\Lambda$ are the sets obtained by plucking a column $c\in\Omega$ with $c\notin\{z-1,z,z+1\}$. They are double windows all of whose gaps are perfect.
\item Every upper cover in $\cG_\Lambda$ of a double window is a perfect window.
\end{enumerate}
\end{lemma}

\begin{proof}
(a) The single columns of such a window are the $h$ columns of $\Omega\sm\{z\}$. Going along the arc $[z+1,z-1]$, we may choose the lone vertex of the first single column, and then the condition that each gap is perfect determines the lone vertex of the next single column. Both sets obtained in this way are perfect windows. Exchanging all lone vertices preserves the property that two lone vertices are unlike.

(b) A necklace in $\cG_\Lambda$ is a perfect necklace, and it exists only if $k\equiv\mu$ (Lemma~\ref{lem:census}). Let $k\equiv\mu$, and let $X$ be a perfect window in $\cG_\Lambda$ with empty column $z$. Let $a$ and $b$ be the last and the first single column of $X$ on the arc $[z+1,z-1]$. Exactly one vertex $u$ of the column $z$ makes the gap $(a,z)$ of $X\cup\{u\}$ perfect. The necklace $X\cup\{u\}$ has $h+1$ gaps, of which at least $h$ are perfect, and the number of its perfect gaps is congruent to $\mu\equiv h+1$ by Lemma~\ref{lem:gapcalc}(d). So all its gaps are perfect, and it is the only perfect necklace that contains $X$. In particular perfect necklaces exist in $\cG_\Lambda$. As in (a), a perfect necklace with the full columns $\Lambda$ is determined by the lone vertex of one of its single columns, so there are exactly two.

(c) A lower cover of $X$ in $\cG_\Lambda$ is obtained by plucking a single column $c$, and by Lemma~\ref{lem:layerfaces}(b) the lone vertex of $c$ must be a cut vertex of $X$. If $c=z\pm 1$, then $c$ is the first or the last column of the arc of non-empty columns of $X$, and plucking it leaves a connected set. Otherwise $c$ is an inner column of this arc, and plucking it gives a disconnected set $Y$ with the two empty columns $z$ and $c$, which are not consecutive; so $Y$ is a double window. Its gaps are gaps of $X$, and $P(Y)\ge P(X)$ by Lemma~\ref{lem:Pmono}.

(d) Such an upper cover is a cell of $\Ttop$ with exactly one empty column and $j+1$ full columns. By Lemma~\ref{lem:census} it is a perfect window.
\end{proof}

\subsection{The case \texorpdfstring{$k\equiv\mu$}{k = mu}: spanning trees}

\begin{proposition}\label{prop:eone}
If $k\equiv\mu$, then $\cG_\Lambda$ is matchable.
\end{proposition}

\begin{proof}
Let $B^0$ and $B^1$ be the two perfect necklaces of Lemma~\ref{lem:contents}(b). For $\varepsilon\in\{0,1\}$ and $z\in\Omega$, let $u^\varepsilon_z$ be the lone vertex of the column $z$ in $B^\varepsilon$, and let $\cG^\varepsilon$ consist of the cells
\[
B^\varepsilon;\qquad B^\varepsilon\sm\{u^\varepsilon_z\}\ \ (z\in\Omega);\qquad B^\varepsilon\sm\{u^\varepsilon_z,u^\varepsilon_{z'}\}\ \ (z,z'\in\Omega\ \text{not consecutive in}\ \Zn).
\]
The sets of the second kind are perfect windows, and by Lemma~\ref{lem:contents}(a),(b) every perfect window of $\cG_\Lambda$ occurs exactly once, in $\cG^0$ or in $\cG^1$. By Lemma~\ref{lem:contents}(c), the sets of the third kind are exactly the lower covers in $\cG_\Lambda$ of the windows of the second kind. The lower covers of $B^\varepsilon$ in $\cG_\Lambda$ are the windows $B^\varepsilon\sm\{u^\varepsilon_z\}$. Finally, $\cG^0$ and $\cG^1$ are disjoint, because a cell of $\cG^\varepsilon$ has at least $h-1\ge 2$ single columns and their lone vertices lie in $B^\varepsilon$. Hence $\cG_\Lambda$ splits into $\cG^0$, $\cG^1$ and a set of double windows, which are D-cells.

The set $\cG^\varepsilon$ is the set $\cC$ of Lemma~\ref{lem:cone} for $U=B^\varepsilon$, for $W=\{u^\varepsilon_z:z\in\Omega\}$ and for the graph $\Gamma_\Omega$ of Lemma~\ref{lem:nonneighbour}, where we identify $u^\varepsilon_z$ with $z$. This graph is connected because $|\Omega|\ge 4$, and Lemma~\ref{lem:cone} gives an acyclic matching on $\cG^\varepsilon$ whose critical cells are double windows.
\end{proof}

\begin{figure}[ht]
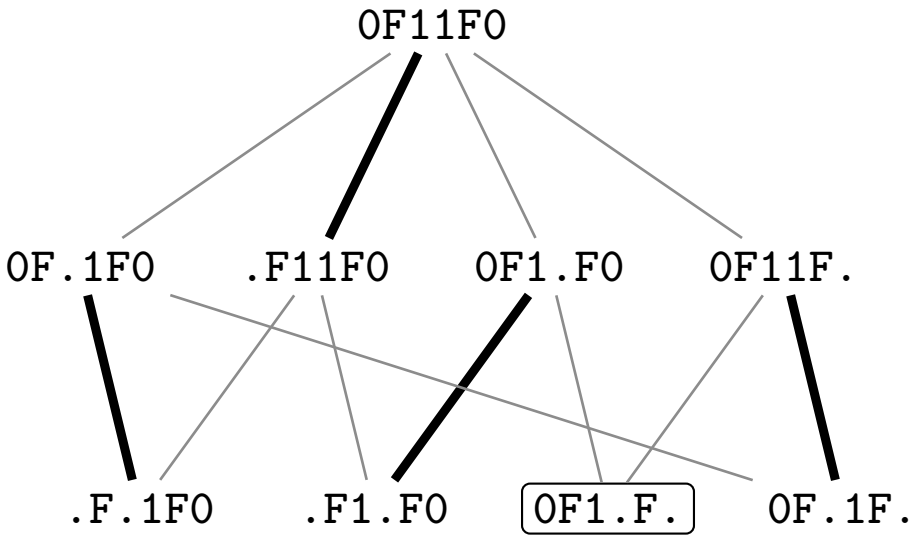

\centering
\figHasseCone
\caption{The case $k\equiv\mu$: the set $\cG^0$ for $CL_6$, $k=6$ and $\Lambda=\{1,4\}$, so that $\Omega=\{0,2,3,5\}$ and $B^0=\w{0F11F0}$. The graph $\Gamma_\Omega$ has the edges $02$, $03$, $25$ and $35$, and the spanning tree with root $0$ consists of the first three. Thick lines are the pairs of the matching. The boxed double window corresponds to the edge $35$, which is not in the tree; it is critical.}
\label{fig:hassecone}
\end{figure}

Explicitly, choose a spanning tree of $\Gamma_\Omega$ with root $z_0$. Then $B^\varepsilon$ is matched with the window obtained by plucking $z_0$, and the window $B^\varepsilon\sm\{u^\varepsilon_z\}$ with $z\ne z_0$ is matched with the double window obtained by also plucking the parent of $z$. Figure~\ref{fig:hassecone} shows an example.

\subsection{The case \texorpdfstring{$k\not\equiv\mu$}{k != mu}: unique upper covers}

If $k\not\equiv\mu$, there is no necklace above the perfect windows, so they must all be matched downwards. This is possible because of the following consequence of the parity of the number of perfect gaps.

\begin{lemma}\label{lem:parity}
Let $k\not\equiv\mu$. Let $Y\in\cG_\Lambda$ be a double window all of whose gaps are perfect, and suppose that each of its two arcs of non-empty columns contains a single column. Then $Y$ has exactly one upper cover in $\cG_\Lambda$.
\end{lemma}

\begin{proof}
Let $z$ and $z'$ be the empty columns of $Y$. By Lemma~\ref{lem:contents}(d), the upper covers of $Y$ in $\cG_\Lambda$ are the perfect windows of the form $Y\cup\{u\}$, where $u$ is a vertex of the column $z'$ or of the column $z$.

Let $u$ be a vertex of the column $z'$. The window $Y\cup\{u\}$ has the gaps of $Y$ and two more gaps, which end and begin at $z'$; here we use that both arcs contain a single column. Let $p(u)\in\{0,1,2\}$ be the number of perfect gaps among these two. If $\bar u$ is the other vertex of the column $z'$, then $p(\bar u)=2-p(u)$, because $u$ and $\bar u$ are unlike. In the same way we define $q(u')$ for a vertex $u'$ of the column $z$, and $q(\bar u')=2-q(u')$.

The set $Y\cup\{u,u'\}$ is a necklace with $h+1$ single columns. Its gaps are the $h-3$ gaps of $Y$, which are perfect, and the four gaps at the columns $z'$ and $z$. By Lemma~\ref{lem:gapcalc}(d),
\[
(h-3)+p(u)+q(u')\equiv\mu ,
\]
and $h+1\equiv k\not\equiv\mu$. So $p(u)+q(u')$ is odd. If $p(u)=1$, then $p(\bar u)=1$ as well, so no window $Y\cup\{u\}$ is perfect, and $q$ takes the values $0$ and $2$, so exactly one window $Y\cup\{u'\}$ is perfect. If $p(u)\ne 1$, the same argument applies with the roles of $z$ and $z'$ exchanged.
\end{proof}

\begin{proposition}\label{prop:ezero}
Let $k\not\equiv\mu$. For a perfect window $X\in\cG_\Lambda$ with empty column $z$, let $c$ be the second element of $\Omega$ after $z$ in the cyclic order of $\Zn$, and let $\psi(X)$ be obtained from $X$ by plucking the column $c$. Then the pairs $(\psi(X),X)$ form an acyclic matching on $\cG_\Lambda$ in which every A-cell is matched. In particular, $\cG_\Lambda$ is matchable.
\end{proposition}

\begin{proof}
By Lemma~\ref{lem:contents}(b), the A-cells of $\cG_\Lambda$ are the perfect windows, and there is no B-cell. Let $X$, $z$ and $c$ be as in the statement, and let $c_1$ be the first element of $\Omega$ after $z$, so that $z,c_1,c$ follow each other in $\Omega$. Then $c\ne z+1$, and $c\ne z-1$ because $|\Omega|\ge 4$. By Lemma~\ref{lem:contents}(c), $\psi(X)$ is a lower cover of $X$ in $\cG_\Lambda$, and it is a double window all of whose gaps are perfect. Its arc of non-empty columns between $z$ and $c$ contains the single column $c_1$, and the other arc contains the $|\Omega|-3\ge 1$ remaining columns of $\Omega$. By Lemma~\ref{lem:parity}, $X$ is the only upper cover of $\psi(X)$ in $\cG_\Lambda$. Hence the pairs $(\psi(X),X)$ form a matching, and it is acyclic by Lemma~\ref{lem:private}.
\end{proof}

\begin{figure}[ht]
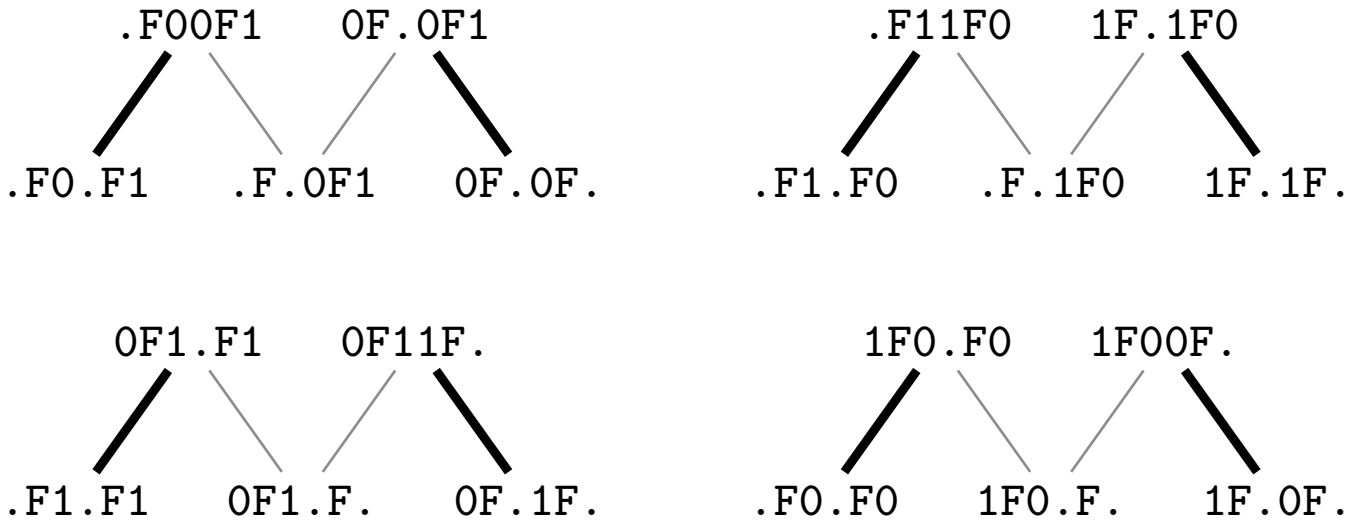

\centering
\figHassePrivate
\caption{The case $k\not\equiv\mu$: the eight perfect windows of the group $\cG_\Lambda$ for $M_{12}$, $k=6$ and $\Lambda=\{1,4\}$, each with its partner $\psi(X)$ below it. Thick lines are the pairs of the matching, thin lines the other relations $Y\cov X$ between the cells shown. No partner has a second upper cover.}
\label{fig:hasseprivate}
\end{figure}

Figure~\ref{fig:hasseprivate} shows the group of the second running example. The assumption on the two arcs in Lemma~\ref{lem:parity} cannot be dropped: for $M_{12}$ and $k=6$, the double window $\w{.F.1F0}$ lies below the two perfect windows $\w{.F11F0}$ and $\w{1F.1F0}$. The rule of Proposition~\ref{prop:ezero} never produces such a cell.

\subsection{Proof of Theorem~\ref{thm:ladders}}

\begin{theorem}\label{thm:top}
For every $k$ in the dense range, the top part $\Ttop$ is matchable.
\end{theorem}

\begin{proof}
By Lemma~\ref{lem:pendant}(c) it suffices to find an acyclic matching on $\cT'$ in which every A-cell and every B-cell of $\cT'$ is matched; together with $\Pi$ it matches all A-cells and B-cells of $\Ttop$. We sort $\cT'$ by $\Lambda$. The groups with $j-1$ full columns consist of D-cells, the groups with $j$ full columns are treated in Lemma~\ref{lem:groupj}, and the groups with $j+1$ full columns in Propositions~\ref{prop:eone} and~\ref{prop:ezero}. Lemma~\ref{lem:patchwork} combines these matchings.
\end{proof}

\begin{proof}[Proof of Theorem~\textup{\ref{thm:layers}(b)}]
Let $n\ge 5$ and $3\le k\le 2n-6$. For $k\le n-2$ the layer $R_k$ is matchable by Corollary~\ref{cor:small}. For $k\ge n-1$, by Corollary~\ref{cor:topclosed} it suffices that $\cS$, $\Tlow$ and $\Ttop$ are matchable, and this is Proposition~\ref{prop:strips}, Theorem~\ref{thm:low} and Theorem~\ref{thm:top}.
\end{proof}

\begin{proof}[Proof of Theorem~\textup{\ref{thm:ladders}}]
Let $n\ge 5$ and $3\le k\le 2n-5$, and let $G=\G tn$, so that $N=2n$. The layers $R_3,\dots,R_{k-1}$ are matchable by Theorem~\ref{thm:layers}(b), because $k-1\le 2n-6$. Since $N-k\ge 5$, the complex $\Delta_k(G)$ is simply connected by Lemma~\ref{lem:simply}. So Theorem~\ref{thm:reduction}(c) gives $\Delta_k(G)\simeq\bigvee_{\beta_k(G)}S^{2n-k-1}$.
\end{proof}

\section{Further remarks}\label{sec:final}

\subsection{Comparing the two families}

\begin{proposition}\label{prop:betacompare}
Let $n\ge 5$. Then $\beta_k(CL_n)=\beta_k(M_{2n})$ for $3\le k\le n-2$, and $\beta_{n-1}(CL_n)=\beta_{n-1}(M_{2n})+2$.
\end{proposition}

\begin{proof}
By~\eqref{eq:beta} we have to compare the numbers $c_k$ of connected $k$-sets and $b_{k+1}$ of $2$-connected $(k+1)$-sets. A set $X$ with fewer than $n$ vertices has an empty column; let $z$ be the smallest one, and let $A=[z+1,z-1]$. Let $\varphi$ and $\varphi'$ be the maps of Lemma~\ref{lem:arc} for the arc $A$ in $CL_n$ and in $M_{2n}$. Both maps preserve full, single and empty columns, so $X\mapsto\varphi'^{-1}(\varphi(X))$ is a bijection from the sets of $CL_n$ with smallest empty column $z$ onto the sets of $M_{2n}$ with smallest empty column $z$. It preserves connectivity and $2$-connectivity, because both $\varphi$ and $\varphi'$ are isomorphisms of induced subgraphs onto $G_{2\times(n-1)}$. Hence $c_k$ and $b_{k+1}$ agree for the two ladders as long as $k+1\le n-1$, and so does $c_{n-1}$.

It remains to compare the $2$-connected $n$-sets. Those with an empty column are counted in the same way for both ladders. An $n$-set without empty column has only single columns, and by the proof of Proposition~\ref{prop:kn2} it is $2$-connected if and only if it is one of the two rails of $CL_n$; there is no such set in $M_{2n}$. Hence $b_n(CL_n)=b_n(M_{2n})+2$.
\end{proof}

Consequently, $\Delta_k(CL_n)$ and $\Delta_k(M_{2n})$ are homotopy equivalent for $2\le k\le n-2$, and they differ for $k=n-1$; compare Table~\ref{tab:numbers}.

\subsection{The remaining values of \texorpdfstring{$k$}{k}}\label{sec:remaining}

Theorem~\ref{thm:ladders} does not cover $k\in\{2n-4,2n-3,2n-2\}$. Let $G=\G tn$ with $n\ge 5$.

\smallskip\noindent\emph{The case $k=2n-2$.} The complex $\Delta_{2n-2}(G)$ is void. Its facets would be the pairs $\{u,v\}$ whose removal disconnects $G$, and there are no such pairs: removing two vertices of one column leaves a full rectangle with $n-1$ columns, and removing two vertices of different columns leaves a necklace with at most one junction, which is connected by the argument of Lemma~\ref{lem:neckconn}(a). In other words, the ladders are $3$-connected; compare~\cite[Example~2.8]{BDJRSX-cut}.

\smallskip\noindent\emph{The case $k=2n-3$.} A set $X$ of $2n-3$ vertices is disconnected if and only if $V\sm X=N(u)$ for some vertex $u$. Indeed, if $X$ has an empty column, it has exactly one single column, and it is connected by Lemma~\ref{lem:conn}(a). Otherwise $X$ is a necklace with three single columns, and by Lemma~\ref{lem:neckconn}(a) it is disconnected only if it has two junctions; these share a column, the lone vertex $u$ of that column is isolated in $X$, and $V\sm X=N(u)$. Conversely, if $V\sm X=N(u)$, then $u$ is isolated in $X$. So the facets of $\Delta_{2n-3}(G)$ are the sets $N(u)$, and $\Delta_{2n-3}(G)$ is the neighbourhood complex of $G$ in the sense of Lov\'asz~\cite{Lovasz}. For a bipartite ladder it has two connected components, one on each colour class.

\smallskip\noindent\emph{Computations.} Table~\ref{tab:remaining} lists the non-zero reduced Betti numbers $\tilde b_i=\dim\Hr_i(\Delta_k(G);\mathbb F)$ for $k\in\{2n-4,2n-3\}$ and $n\in\{5,6\}$. We computed them for $\mathbb F=\mathbb F_2$ and for $\mathbb F=\mathbb F_3$, with the same results. For the non-bipartite ladders $CL_5$ and $M_{12}$ and $k=2n-4$, the homology is concentrated in degree $3$, and its dimension is $\beta_{2n-4}$. For the bipartite ladders $M_{10}$ and $CL_6$ the complex $\Delta_{2n-4}$ has homology in the two degrees $2$ and $3$. So it is not homotopy equivalent to a wedge of spheres of one dimension, and by Theorem~\ref{thm:reduction}(b) the layer $R_{2n-5}$ is not matchable for these two graphs. This is the layer with $h=2$, where the arguments of Sections~\ref{sec:low} and~\ref{sec:top} stop, since they use $h\ge 3$.

\begin{table}[ht]
\centering\small
\begin{tabular}{lllll}
\toprule
& $CL_5$ & $M_{10}$ & $CL_6$ & $M_{12}$\\\midrule
$k=2n-4$ & $\tilde b_3=11$ & $\tilde b_2=1,\ \tilde b_3=2$ & $\tilde b_2=1,\ \tilde b_3=13$ & $\tilde b_3=16$\\
$k=2n-3$ & $\tilde b_1=1$ & $\tilde b_0=1,\ \tilde b_1=2$ & $\tilde b_0=1,\ \tilde b_1=2$ & $\tilde b_1=1$\\\bottomrule
\end{tabular}
\medskip
\caption{The non-zero reduced Betti numbers of $\Delta_{2n-4}(\G tn)$ and $\Delta_{2n-3}(\G tn)$ for $n\in\{5,6\}$, over $\mathbb F_2$ and over $\mathbb F_3$. The graphs $M_{10}$ and $CL_6$ are bipartite.}
\label{tab:remaining}
\end{table}

\begin{question}
Is $\Delta_{2n-4}(\G tn)$ homotopy equivalent to a wedge of $\beta_{2n-4}(\G tn)$ spheres of dimension $3$ for every non-bipartite ladder with $n\ge 5$? What are the homotopy types of $\Delta_{2n-4}$ and $\Delta_{2n-3}$ for the bipartite ladders?
\end{question}

\subsection{Shellability}\label{sec:shell}

For the grid, the theorem of Chandrakar, Hazra, Rout and Singh~\cite{CHRS} gives more than the homotopy type: the complexes $\Delta_k(G_{2\times m})$ are shellable. Our method works on the Alexander dual and gives no information about shellability. A randomised greedy search found shelling orders of $\Delta_k(\G tn)$ for $n\in\{5,6\}$, both values of $t$ and all $3\le k\le 2n-5$, and each order was checked independently.

\begin{question}
Is $\Delta_k(\G tn)$ shellable for all $n\ge 5$ and $3\le k\le 2n-5$?
\end{question}

\subsection{Computer checks}

The results of this paper were checked by computer in small cases, independently of the proofs.
\begin{itemize}
\item The homology of $\Delta_k(\G tn)$ over $\mathbb F_2$ and $\mathbb F_3$ for $n\in\{5,6\}$ and all $k$, over $\mathbb F_2$ for $n=7$ and $3\le k\le 9$, and over $\mathbb F_2$ and $\mathbb F_3$ for $\Delta_k(G_{2\times m})$ with $m\le 5$, agrees with Theorems~\ref{thm:ladders} and~\ref{thm:grid} and with~\cite[Theorem~6.4]{BDJRSX-cut} for $k=2$.
\item The matchings of Sections~\ref{sec:grid}--\ref{sec:top} were implemented exactly as stated. For all layers $R_k$ with $3\le k\le 2n-6$ of both ladders with $5\le n\le 10$, and for all layers of the grids $G_{2\times m}$ with $3\le m\le 8$, a separate program confirmed that they are acyclic matchings whose critical cells are D-cells.
\item In all these cases the number of critical cells is $\beta_k+\beta_{k+1}$. This is forced: if $R_k$ is matchable and Lemma~\ref{lem:shape} applies to $k$ and $k+1$, the two cells of each pair cancel in $\chir(K_{k+1})-\chir(K_k)=\sum_{X\in R_k}(-1)^{|X|-1}$, so the number of critical cells is $(-1)^{k-1}\big(\chir(K_{k+1})-\chir(K_k)\big)=\beta_k+\beta_{k+1}$ by Lemma~\ref{lem:count}.
\end{itemize}
The programs are included as ancillary files with the arXiv version of this paper.

\noindent {\bf Acknowledgement:}  The authors also acknowledge that the free version of ChatGPT was used only for grammatical corrections for the manuscript.

\smallskip

\noindent {\bf Data availability:} The authors declare that all data supporting the findings of this study are available within the article.

\smallskip

\noindent {\bf Declarations}

\noindent {\bf Conflict of interest:} No potential conflict of interest was reported by the authors.

\end{document}